\documentclass[12pt,a4paper]{amsart}
\usepackage{amsmath,amsfonts,amsthm,amsopn,amssymb,enumitem}
\usepackage[a4paper]{geometry}
\usepackage{mathpazo}
\usepackage{xcolor}
\usepackage[colorlinks=true]{hyperref}
\hypersetup{urlcolor=blue, citecolor=red, linkcolor=blue}

\usepackage{cite}

\newcommand{\intR}{\int_{\mathbb R^N}}
\numberwithin{equation}{section}
\newcommand{\e}{\varepsilon}

\newcommand{\R}{\mathbb{R}}
\newcommand{\N}{\mathbb{N}}

\newcommand{\RN}{{\mathbb{R}^N}}

\newcommand{\weakto}{\rightharpoonup}
\DeclareMathOperator*{\essinf}{ess\,inf}
\DeclareMathOperator*{\esssup}{ess\,sup}

\DeclareMathOperator{\supp}{supp}

\newcommand{\beq}{\begin{equation}}
\newcommand{\eeq}{\end{equation}}

\newcommand{\hexp}{\vartheta}   

\newtheorem{theorem}{Theorem}[section]
\newtheorem*{theorem*}{Theorem}
\newtheorem{lemma}[theorem]{Lemma}

\newtheorem{definition}[theorem]{Definition}
\newtheorem{proposition}[theorem]{Proposition}
\newtheorem{corollary}[theorem]{Corollary}
\theoremstyle{definition}
\newtheorem{remark}[theorem]{Remark}

\begin{document}

\title[Bounded solutions for a quasilinear equation]{Existence of 
positive bounded solutions for a class of quasilinear Schr\"odinger type equations}

\author[A. M. Candela]{Anna Maria Candela}
\address{Dipartimento di Matematica, Universit\`a degli Studi di Bari Aldo Moro, Italy}
\email{annamaria.candela@uniba.it}

\author[S. Caputo]{Sabrina Caputo}
\address{Dipartimento di Matematica, Universit\`a degli Studi di Bari Aldo Moro, Italy}
\email{s.caputo28@phd.uniba.it}

\author[G. Vaira]{Giusi Vaira}
\address{Dipartimento di Matematica, Universit\`a degli Studi di Bari Aldo Moro, Italy}
\email{giusi.vaira@uniba.it}
\thanks{All the authors are members of the Research Group INdAM--GNAMPA}


\begin{abstract}
We study the existence of a positive weak bounded solution 
for a class of quasilinear problems with subcritical growth 
which generalizes the so-called modified nonlinear Schr\"odinger equation. 
By combining an approximation scheme on bounded domains with a perturbation 
by coercive potentials, we develop a variational approach which allows us 
to treat bounded external potentials, in particular finite potential wells. 
The existence result holds for every $\lambda$ larger than an explicit threshold, 
and for every $\lambda>0$ if the coefficient of the pure power term vanishes at infinity.
\end{abstract}

\maketitle

\section{Introduction}

In this paper we look for a weak bounded solution of the quasilinear elliptic equation
\beq\label{pb0}
-{\rm div}\left(A(x, u)|\nabla u|^{p-2}\nabla u\right)+
\frac 1 p A_t (x, u)|\nabla u|^p+V(x)|u|^{p-2}u=f(x, u)\quad \mbox{in}\ \mathbb R^N,
\eeq
where $N\geq 2$, $1<p<N$, $A:\mathbb R^N\times \mathbb R\to\R$ 
is a $C^1$-Carath\'eodory function with partial derivative 
$A_t(x, t)=\frac{\partial A}{\partial t}(x, t)$, $V:\RN \to \R$ 
is a suitable potential and $f:\RN\times\R\to\R$ is a given Carath\'eodory function 
with subcritical growth. As usual, $p^*:=\frac{Np}{N-p}$ denotes the critical Sobolev exponent.

Equation \eqref{pb0} is a quasilinear elliptic equation which generalizes 
the classical $p$-Laplacian equation. It arises from variational principles 
involving nonstandard growth and weighted energies, and it is a flexible model capable 
of describing different physical, geometric and analytical phenomena.
Indeed, quasilinear elliptic equations involving the $p$-Laplacian 
and its generalizations appear, for instance, 
in the study of non-Newtonian (power-law) fluids, 
where the operator $|\nabla u|^{p-2}\nabla u$ is typical of fluids 
whose viscosity depends on the shear rate. The coefficient $A(x,u)$ 
may encode spatially varying viscosity, temperature dependence or chemical concentration effects.
Applications include polymer flows, electrorheological fluids, and shear-thinning 
or shear-thickening materials (see, e.g., \cite{Lions1969, Ruzicka2000}). 
Also in nonlinear elasticity, power-law stress--strain relations 
lead to quasilinear elliptic equations of the above type; 
the dependence on $u$ models materials whose stored energy 
depends explicitly on the deformation state. 
Applications include nonlinear membranes, anisotropic materials 
and hyperelastic models (see, e.g., \cite{Antman2005, Ciarlet1988}). 
Moreover, the generalized $p$-Laplacian models nonlinear diffusion 
in porous media (slow diffusion if $p>2$, fast diffusion if $1<p<2$), 
and diffusion with concentration-dependent mobility 
through the coefficient $A(x,u)$ (see, e.g., \cite{Vazquez2007}).

When $p=2$, equation \eqref{pb0} reduces to the Schr\"odinger-type equation 
with heterogeneous diffusion
\[
-{\rm div}(A(x,u)\nabla u) +\frac 1 2 A_t(x, u)|\nabla u|^2+ V(x)u = f(x,u)\quad \mbox{in}\ \RN,
\]
which has many applications in nonlinear optics, plasma physics 
and condensed matter theory 
(see, e.g., \cite{Cazenave2003, PoppenbergSchmittWang2002} and references therein). 
A particularly relevant model is obtained for $p=2$ and $A(x, t)=1+2t^2$: 
in this case \eqref{pb0} becomes the so-called modified nonlinear Schr\"odinger equation
\[
-\Delta u - u\,\Delta(u^2)+V(x)u=f(x, u)\quad \mbox{in}\ \RN
\]
(see \cite{LiuWang2003, LiuWangWang2004, PoppenbergSchmittWang2002}). 
We point out that, for $A(x,t)=1+2t^2$, assumption $\boldsymbol{(A_3)}$ below reads 
\[
\mu-2 + 2 (\mu-4) t^2\ \ge\ \alpha_1(1+2t^2),
\] 
which holds if and only if $\alpha_1\le\mu-4$; 
hence it requires $\mu>4$. Since, by \eqref{uppermu} below, $\mu\le r<2^*$, 
this is possible only if $2^*>4$, i.e., our assumptions 
cover this model only for $N=3$, which is exactly the dimension 
required by many physical phenomena.

When $A(x, t)\equiv 1$, equation \eqref{pb0} reduces to the $p$-Laplacian equation
\beq\label{pb1}
-\Delta_p u+V(x)|u|^{p-2}u=f(x, u) \quad \mbox{in}\ \mathbb R^N,
\eeq
which has been widely investigated starting from the pioneering 
papers \cite{BartschWang1995, Rabinowitz1992} (dealing with the case $p=2$). 
Equation \eqref{pb1} has a variational structure, but the variational tools 
cannot be applied in a standard way due to the lack of compactness; 
however, the existence of solutions of \eqref{pb1} can be obtained 
under suitable conditions on the potential $V$ (see, e.g., \cite{LiuZheng2011} and references therein).

Obviously, the same kind of difficulties arise when one considers
 the more general equation \eqref{pb0}, but the presence of 
the coefficient $A(x, u)$, which depends on the solution itself, 
makes the variational approach more complicated.
In fact, the functional associated with equation \eqref{pb0} is
\beq\label{funz}
I_V(u)=\frac 1 p\intR A(x, u)|\nabla u|^p\, dx +\frac 1p \intR V(x)|u|^p\, dx-\intR F(x, u)\, dx,
\eeq
with $F(x, t)=\int_0^t f(x, s)\, ds$. If $A(x,\cdot)$ is unbounded, 
this functional is not well defined in the whole space $W^{1, p}(\RN)$; 
moreover, even when it is, if $A_t(x, t)\not\equiv 0$ then $I_V$ is 
G\^ateaux differentiable only along directions in $W^{1, p}(\RN)\cap L^\infty(\RN)$.

In \cite{ArcoyaBoccardo1996, CaninoDegiovanni1995, CorvellecDegiovanniMarzocchi1993} 
this problem, stated in a bounded domain, 
has been overcome by introducing a suitable definition of critical point 
for non-differentiable functionals. 
Moreover, in unbounded domains some existence results have been obtained 
by using non-smooth techniques (see \cite{ArioliGazzola1998}), 
by a constrained minimization argument 
(see \cite{LiuWang2003, LiuWangWang2004, PoppenbergSchmittWang2002}), 
or by means of an approximation scheme via a $q$-Laplacian regularization (see \cite{LiuLiuWang2013}).

A different variational approach has been introduced 
in \cite{CandelaPalmieri2006, CandelaPalmieri2009, CandelaPalmieri2009I}
on bounded domains and then extended to unbounded ones 
in \cite{CandelaPalmieriSalvatore2025, CandelaSalvatore2020, CandelaSalvatoreSportelli2022}. 
There, it is shown that the functional $I_V$ is $C^1$ in the Banach space 
$X:=W^{1, p}(\RN)\cap L^\infty(\RN)$, equipped with the intersection norm, 
and some abstract critical point theorems are proved in this setting 
under a weaker compactness condition. 
If $V(x)\equiv 1$, this abstract approach has been applied 
in \cite{CandelaSalvatore2020} to prove the existence of a radial bounded solution 
of \eqref{pb0} with $A(x, t)$ quite general, 
but with all the involved functions radially symmetric. 
When $V$ is not constant, in \cite{CandelaSalvatoreSportelli2022} 
the existence of a bounded solution of \eqref{pb0} has been obtained by assuming that
\beq\label{ipVCSS}
\essinf_{x\in\RN}V(x)>0,\qquad \lim_{|x|\to+\infty}\int_{B_1(x)}\frac{1}{V(y)}\, dy=0.
\eeq
These assumptions on $V$ ensure a compact embedding into 
suitable Lebesgue spaces on $\RN$. 
However, in the general setting, the lack of compactness is not the only difficulty, 
and in \cite{CandelaSalvatoreSportelli2022} an approximation argument is also used: 
for each $k\in\mathbb N$, an approximating problem is introduced 
on the open ball $B_k$ of radius $k$ centered at the origin, 
with the corresponding functional $I_k$, i.e., the restriction 
of $I_V$ to functions supported in $B_k$. Then, under suitable assumptions, 
it is shown that for all $k\in\mathbb N$ the approximating problem has 
a weak bounded solution $u_k$ in the Banach space $X_{B_k}$ defined in Section \ref{coercivo}, 
and a nontrivial solution of \eqref{pb0} is obtained, under assumption \eqref{ipVCSS}, 
as a suitable limit of the sequence $(u_k)_k$.

In this paper we consider a class of external potentials $V$ which 
do not satisfy \eqref{ipVCSS}, and we prove the existence 
of a nontrivial weak bounded solution of \eqref{pb0} 
when $V$ is bounded. 
More precisely, we assume that $V:\mathbb R^N\to\R$ satisfies:
\begin{itemize}
\item[$\boldsymbol{(V_1)}$] $V\in C(\mathbb R^N, \mathbb R)$;
\item[$\boldsymbol{(V_2)}$] there exists $m>0$ such that $V(x)\geq m$ for all $x\in\RN$;
\item[$\boldsymbol{(V_3)}$] $V\in L^\infty(\RN)$.
\end{itemize}
A typical example is a finite potential well, i.e., 
a potential $V$ satisfying $\boldsymbol{(V_1)}$--$\boldsymbol{(V_2)}$ 
and $\displaystyle \lim_{|x|\to+\infty}V(x)=V_\infty\in\R$, 
which clearly implies $\boldsymbol{(V_3)}$. 
We remark that no assumption on the behaviour of $V$ at infinity is needed in our arguments: 
the compactness threshold $\mathfrak c^*$ in \eqref{livcrit} below depends on $V$ 
only through the embedding constant $\mathcal S_V$. 
By $\boldsymbol{(V_2)}$--$\boldsymbol{(V_3)}$, the norm 
\[
\|u\|_V:=\left(\int_{\mathbb R^N}|\nabla u|^p\, dx +
\int_{\mathbb R^N}V(x) |u|^p\, dx\right)^{\frac 1 p}
\]
is equivalent to the standard norm of $W^{1,p}(\RN)$; hence, from now on, 
we equip $X=W^{1,p}(\RN)\cap L^\infty(\RN)$ with the norm 
\[
\|u\|_{X}:=\|u\|_V+|u|_\infty.
\]

Moreover, we assume that $A:\RN\times\R\to\R$ satisfies:
\begin{itemize}
\item[$\boldsymbol{(A_0)}$] 
$A(x, t)$ is a $C^1$-Carath\'eodory function, i.e., $A(\cdot, t)$
is measurable for all $t\in\R$ and $A(x, \cdot)$ is of class $C^1$ for a.e. $x\in\RN$;
\item[$\boldsymbol{(A_1)}$] for any $\rho>0$ we have that
\[
\sup_{|t|\leq \rho} |A(\cdot, t)|\in L^\infty(\mathbb R^N), \qquad  
\sup_{|t|\leq \rho} |A_t(\cdot, t)|\in L^\infty(\mathbb R^N);
\]
\item[$\boldsymbol{(A_2)}$] 
a constant $\alpha_0>0$ exists such that
\[
A(x, t)\geq \alpha_0\quad\mbox{for a.e. } x\in \mathbb R^N \mbox{ and for all } t\in\mathbb R;
\]
\item[$\boldsymbol{(A_3)}$] there exist $\mu > p$ and $\alpha_1>0$ such that
\[
(\mu-p)A(x, t)-A_t(x, t) t\geq \alpha_1 A(x, t)
\quad\mbox{for a.e. } x\in \mathbb R^N \mbox{ and for all } t\in\mathbb R;
\]
\item[$\boldsymbol{(A_4)}$] a constant $\alpha_2>0$ exists such that
\[
pA(x, t)+A_t(x, t) t\geq \alpha_2 A(x, t)\quad
\mbox{for a.e. } x\in \mathbb R^N \mbox{ and for all } t\in\mathbb R.
\]
\end{itemize}

Taking $t=0$ in $\boldsymbol{(A_3)}$ and $\boldsymbol{(A_4)}$ 
and using $\boldsymbol{(A_2)}$, we see that necessarily
\beq\label{alfa12}
\alpha_1\leq \mu-p\qquad\mbox{and}\qquad \alpha_2\leq p.
\eeq

Finally, although it is possible to consider more general 
nonlinearities $f(x, t)$, in order to fix ideas we consider
\beq\label{gxt}
f(x, t):=\lambda h(x)|t|^{r-2}t+g(x)|t|^{q-2}t,
\qquad \hbox{with $\lambda>0$, $p<r<q<p^*$,}
\eeq
and we assume:
\begin{itemize}
\item[$\boldsymbol{(f_0)}$] $h\in L^{\hexp}(\RN)$ 
with $\hexp:=\frac{p^*}{p^*-r}$, 
such that $h(x)\geq 0$ a.e. in $\RN$ but $h\not\equiv 0$;
\item[$\boldsymbol{(f_1)}$] 
$g\in C(\RN)\cap L^\infty(\RN)$ such that $g(x)\geq 0$ for all $x\in\RN$.
\end{itemize}
We set
\beq\label{ginf}
g_\infty:=\limsup_{|x|\to+\infty}g(x)\in[0,|g|_\infty].
\eeq
By a weak (bounded) solution of 
\beq\label{pb0bis}
\begin{split}
&-{\rm div}\left(A(x, u)|\nabla u|^{p-2}\nabla u\right)+
\frac1p A_t (x, u)|\nabla u|^p+V(x)|u|^{p-2}u\\
&\phantom{-{\rm div}\left(A(x, u)|\nabla u|^{p-2}\nabla u\right)+}
= \lambda h(x)|u|^{r-2}u+g(x)|u|^{q-2}u
\quad \mbox{in}\ \mathbb R^N,
\end{split}
\eeq
we mean a function $u\in X$ such that 
$\langle dI_V(u), \varphi\rangle=0$ for all $\varphi\in X$, 
with $dI_V$ given by the analogue of \eqref{derfunz} below.
\smallskip

The main result of this paper is the following.

\begin{theorem}\label{main}
Assume that $\boldsymbol{(A_0)}$--$\boldsymbol{(A_4)}$, 
$\boldsymbol{(V_1)}$--$\boldsymbol{(V_3)}$ 
and $\boldsymbol{(f_0)}$--$\boldsymbol{(f_1)}$ hold. 
If
\beq\label{uppermu}
\mu \ \le\ r,
\eeq
with $\mu$ as in $\boldsymbol{(A_3)}$,
then $\lambda^*>0$ exists such that, 
for any $\lambda>\lambda^*$, problem \eqref{pb0bis} admits at least one 
weak bounded solution $u_0$ which is positive, namely $\displaystyle\essinf_{B_R}u_0>0$ 
for every $R>0$. 
\end{theorem}

\begin{remark}
An explicit value of $\lambda^*$ is given in \eqref{lambdastar} below 
(see Lemma \ref{lemmalivelli}).
\end{remark}

The restriction $\lambda>\lambda^*$ is due only to the behaviour of $g$ at infinity: 
the possible loss of compactness is produced by the part of the term $g(x)|u|^{q-2}u$ 
which does not vanish as $|x|\to+\infty$, and the compactness threshold $\mathfrak c^*$ 
defined in \eqref{livcrit} below depends on $g$ only through $g_\infty$. 
In particular, if $g_\infty=0$, there is no loss of compactness 
at positive levels (formally, $\mathfrak c^*=+\infty$), and no restriction on $\lambda$ is needed.

\begin{corollary}\label{corg0}
Assume that $\boldsymbol{(A_0)}$--$\boldsymbol{(A_4)}$, $\boldsymbol{(V_1)}$--$\boldsymbol{(V_3)}$, 
$\boldsymbol{(f_0)}$--$\boldsymbol{(f_1)}$ and \eqref{uppermu} hold. 
If $g_\infty=0$, i.e.,
\[
\lim_{|x|\to+\infty}g(x)=0,
\]
then, for every $\lambda>0$, problem \eqref{pb0bis} 
admits at least one positive weak bounded solution, in the same sense as in Theorem \ref{main}.
\end{corollary}

\begin{remark}
Corollary \ref{corg0} applies, in particular, if we take
$g\equiv0$ in \eqref{pb0bis}, i.e., to the equation
\[
-{\rm div}\left(A(x, u)|\nabla u|^{p-2}\nabla u\right)+
\frac 1 p A_t (x, u)|\nabla u|^p+V(x)|u|^{p-2}u=\lambda h(x)|u|^{r-2}u
\]
in $\mathbb R^N$. In
this case the exponent $q\in(r,p^*)$ plays no role
in the statement and can be fixed arbitrarily.
\end{remark}

\begin{remark}
No smallness assumption on $h$ is needed in Theorem \ref{main}: 
the uniform $L^\infty$ estimate in Step 2 of the proof of 
Proposition \ref{importante} relies on a Brezis--Kato type argument, 
which only uses $h\in L^{\hexp}(\RN)$. We stress that $h$ is not assumed to be bounded.
Since the results of \cite{CandelaSalvatoreSportelli2022}, which we use 
for the auxiliary problems with coercive potentials, require a growth condition 
with constant coefficients (see Remark \ref{rem-CSS}), in the approximation scheme 
we also truncate $h$ (see Section \ref{approximation}); 
all the estimates in Section \ref{approximation} are uniform with respect to this truncation. 
Note also that $\lambda$ is fixed in Proposition \ref{importante}, 
so the constants in that estimate may depend on $\lambda$.
\end{remark}

In order to prove Theorem \ref{main}, we combine the ideas 
of \cite{LiuWang2014} and \cite{CandelaSalvatoreSportelli2022}. 
As in \cite{LiuWang2014}, we use an approximation scheme obtained 
by adding a coercive potential term, so that the modified problem recovers compactness. 
More precisely, for $\e>0$ we consider the functional
\[
I_\e(u):=I_V(u)+\frac \e p\intR W(x)|u|^p\, dx+
\frac\lambda r\intR (h-h_\e)|u|^r\,dx,\quad h_\e:=\min\left\{h,\frac1\e\right\},
\]
where $W(x)\to+\infty$ as $|x|\to+\infty$; 
the truncation of $h$ allows us to apply the results of 
\cite{CandelaSalvatoreSportelli2022}, which require bounded coefficients in the nonlinearity. 
By using the solutions of these problems with coercive potentials 
(obtained through the arguments in \cite{CandelaSalvatoreSportelli2022}), 
we prove that, as $\e\to0$, they converge to a solution of the original problem 
with the finite potential well $V$. 
For the approximating problems associated with $I_\e$, 
instead of the $q$-Laplacian regularization of \cite{LiuWang2014} 
we use the scheme of \cite{CandelaSalvatoreSportelli2022}.

\begin{remark}
Condition $h\in L^{\hexp}(\RN)$ is used in order to guarantee that the functional
\[
\psi: u\in W^{1, p}(\RN) \mapsto \intR h(x)|u|^r\, dx\in \R
\]
is weakly continuous and $\psi'$ is compact on $W^{1, p}(\RN)$
(see \cite[Lemma 1]{JAMB}). It is well known that there are other conditions 
ensuring these properties: for example, the assumption $h\in L^\infty(\RN)$ 
with $\displaystyle\lim_{|x|\to+\infty}h(x)=0$.
\end{remark}

The paper is organized as follows. In Section \ref{coercivo} we introduce 
the auxiliary problem with a coercive potential and we recall the existence 
of a nontrivial weak bounded solution of this auxiliary problem. 
In Section \ref{approximation} we consider perturbations 
of the original problem by coercive potentials, we establish uniform estimates
 for their solutions and, by means of these estimates, we prove Theorem \ref{main} and Corollary \ref{corg0}. 
Finally, in Section \ref{secpos} we show that the solution can be chosen positive.
\smallskip

\noindent
\textbf{Notation.$\; $}
Here and in the following, $|\cdot|$ is the standard norm 
on any Euclidean space as the dimension of the considered vector is clear and no ambiguity arises.\\
Furthermore, we denote by:
\begin{itemize}
\item $B_R(y) = \{x \in \R^N: |x-y| < R\}$ the open ball with center $y$ and radius $R > 0$ in $\R^N$;
\item $B_R = B_R(0)$ for any $R > 0$; 
\item $B_R^c(y)=\R^N\setminus B_R(y)$ and $B_R^c=\R^N\setminus B_R$;
\item $L^\ell(\Omega)$, with $\Omega \subseteq \R^N$ any measurable domain, 
the Lebesgue space with norm 
$|u|_{L^\ell(\Omega)} = \left(\int_\Omega|u|^\ell dx\right)^{1/\ell}$, 
if $1 \le \ell < +\infty$; 
\item $|u|_{\ell} = |u|_{L^\ell(\RN)}$ if $u \in L^\ell(\RN)$;  
\item $\ell' = \frac{\ell}{\ell-1}$ the dual Lebesgue exponent if $1 < \ell < +\infty$;
\item $L^\infty(\RN)$ the space of Lebesgue--measurable 
and essentially bounded functions $u :\RN \to \R$ with norm
$\displaystyle |u|_{\infty} = \esssup_{\RN} |u|$;
\item $W^{1,p}(\R^N)$ the classical Sobolev space equipped with
the standard norm $(|\nabla u|_{p}^p + |u|_{p}^p)^{\frac1p}$;
\item $t^+:=\max\{t,0\}$ the positive part of $t\in\R$;
\item $o_n(1)$ any quantity which tends to $0$ as $n\to+\infty$.
\end{itemize}
 

\section{Problems with coercive potentials}\label{coercivo}

In this section we consider the case of a coercive potential, 
which will be used later to approximate the finite potential well case. 
We consider a fairly general class of potentials, namely we assume:
\begin{itemize}
\item[$\boldsymbol{(W_1)}$] $W\in C(\RN, \R)$ and there exists $m_W>0$ such that $W(x)\geq m_W$ for all $x\in\RN$;
\item [$\boldsymbol{(W_2)}$] $\displaystyle\lim_{|x|\to+\infty}W(x)=+\infty.$
\end{itemize}
We define the Banach space
\[
W^{1, p}_W (\mathbb R^N):=\left\{u\in W^{1, p}(\mathbb R^N)\,:\, 
\int_{\mathbb R^N}W(x) |u|^p\, dx < +\infty\right\}
\]
equipped with the norm
\[
\|u\|_W:=\left(\int_{\mathbb R^N}|\nabla u|^p\, dx +\int_{\mathbb R^N}W(x) |u|^p\, dx\right)^{\frac 1 p},
\]
and we let 
\[
X_W:=W^{1, p}_W(\mathbb R^N)\cap L^\infty(\mathbb R^N),
\] 
which is a Banach space equipped with the norm 
\[
\|u\|_{X_W}:= \|u\|_W+ |u|_\infty.
\]
We remark that, under assumption $\boldsymbol{(W_1)}$, the continuous embedding
\beq\label{ce1}
W^{1, p}_W(\mathbb R^N)\hookrightarrow L^\ell(\mathbb R^N)\quad 
\mbox{for any}\ p\leq \ell\leq p^*
\eeq
holds. Moreover, if also $\boldsymbol{(W_2)}$ is satisfied, then the embedding
\beq\label{ce}
W^{1, p}_W(\RN)\hookrightarrow L^\ell(\R^N)\quad
\mbox{is compact for any}\ p\leq \ell <p^*
\eeq
(see \cite[Theorem 3.1]{BenciFortunato} and \cite{CandelaSalvatoreSportelli2022}).

In what follows, we are interested in the existence of a nontrivial weak bounded solution of the problem
\beq\label{pbaux}
\begin{aligned}
&-{\rm div}\left(A(x, u)|\nabla u|^{p-2}\nabla u\right)+\frac 1 p A_t (x, u)|\nabla u|^p+W(x)|u|^{p-2}u\\
&\phantom{-{\rm div}\left(A(x, u)|\nabla u|^{p-2}\nabla u\right)+}
=\lambda h(x)|u|^{r-2}u+g(x)|u|^{q-2}u\quad\mbox{in}\ \RN.
\end{aligned}
\eeq
Let us define the functional $I_W: X_W \to\mathbb R$,
\[
\begin{aligned}
I_W(u)&=\frac 1 p\int_{\mathbb R^N} A(x, u)|\nabla u|^p\, dx+\frac 1 p \int_{\mathbb R^N} W(x) |u|^p\, dx\\
&\quad - \frac{\lambda}{r}\int_{\mathbb R^N}h(x)|u|^r\, dx -\frac 1 q\intR g(x)|u|^q\, dx.
\end{aligned}
\]
If $\boldsymbol{(f_0)}$ holds, then the term 
$u\mapsto\intR h|u|^r\,dx$ is $C^1$ on $W^{1,p}(\RN)$ by H\"older's inequality, since $h\in L^{\hexp}(\RN)$;
thus, under assumptions $\boldsymbol{(W_1)}$, $\boldsymbol{(A_0)}$, $\boldsymbol{(A_1)}$ 
and $\boldsymbol{(f_0)}$--$\boldsymbol{(f_1)}$, the functional $I_W$ is $C^1$ 
on $X_W$ with Fr\'echet differential given by
\begin{equation}\label{derfunz}
\begin{split}
\langle dI_W(u), \varphi\rangle\ =\ &\int_{\mathbb R^N} A(x, u)|\nabla u|^{p-2}\nabla u\cdot\nabla\varphi\, dx
+\frac 1 p \int_{\mathbb R^N}A_t(x, u)\varphi|\nabla u|^p\, dx\\
&+\int_{\mathbb R^N} W(x) |u|^{p-2}u\varphi\, dx -\lambda\int_{\mathbb R^N} h(x)|u|^{r-2}u\varphi\, dx\\
&-\intR g(x)|u|^{q-2}u\varphi\, dx
\end{split}
\end{equation}
for all $u,\varphi\in X_W$ (see \cite[Proposition 3.10]{CandelaSalvatoreSportelli2022}).

Our first aim is to recall the existence of a nontrivial critical point of $I_W$, 
which can be obtained by following the scheme in \cite{CandelaSalvatoreSportelli2022}.

\begin{theorem}\label{pbcoercivo}
Under assumptions $\boldsymbol{(W_1)}$--$\boldsymbol{(W_2)}$, 
$\boldsymbol{(A_0)}$--$\boldsymbol{(A_4)}$, $\boldsymbol{(f_0)}$--$\boldsymbol{(f_1)}$
and \eqref{uppermu}, if in addition $h\in L^\infty(\RN)$, 
the auxiliary problem \eqref{pbaux} admits 
at least one nontrivial weak bounded solution $u_\infty\in X_W$ 
such that $\alpha^*\le I_W(u_\infty)\le\alpha^{**}$, 
for suitable constants $0<\alpha^*\le\alpha^{**}$.
\end{theorem}

\begin{remark}\label{rem-CSS}
Let us check that, if $h\in L^\infty(\RN)$, the nonlinearity \eqref{gxt} fits 
the framework of \cite{CandelaSalvatoreSportelli2022}. 
By $\boldsymbol{(f_0)}$--$\boldsymbol{(f_1)}$, $h\in L^\infty(\RN)$ and $p<r<q$, 
we have 
\[
|f(x,t)|\le (\lambda |h|_\infty+|g|_\infty)(|t|^{p-1}+|t|^{q-1}),
\]
and 
\[
\frac{f(x,t)}{|t|^{p-2}t}\ \to\ 0 \quad \hbox{as $t\to0$ uniformly a.e. in $\RN$,}
\]
so that \cite[$(g_0)$--$(g_2)$]{CandelaSalvatoreSportelli2022} hold. 
Moreover, since $\mu\le r<q$ and $h,g\ge0$ a.e. in $\RN$, we have that
\[
\mu F(x,t)=\frac{\mu}{r}\lambda h(x)|t|^r+\frac\mu q g(x)|t|^q\le f(x,t)t
\quad\mbox{for a.e. } x\in\RN \mbox{ and all } t\in\R,
\]
that is, the Ambrosetti--Rabinowitz condition \cite[$(g_3)$]{CandelaSalvatoreSportelli2022} holds, 
except for the strict positivity of $F(x,t)$, which may fail where $h=g=0$. 
In \cite{CandelaSalvatoreSportelli2022} strict positivity is used only 
through \cite[Remark 4.3]{CandelaSalvatoreSportelli2022}, 
namely to prove that $I_W(s\bar u)\to-\infty$ as $s\to+\infty$ 
for every $\bar u\ne0$ (see \cite[Proposition 4.9]{CandelaSalvatoreSportelli2022}) 
and to deduce that $\mu\le q$ (see \cite[(4.3)]{CandelaSalvatoreSportelli2022}); 
elsewhere only the inequalities $0\le\mu F(x,t)\le f(x,t)t$ are 
needed (see \cite[Remark 5.3]{CandelaSalvatoreSportelli2022} and 
the proofs of \cite[Proposition 6.3 and Theorem 4.4]{CandelaSalvatoreSportelli2022}). 
Here $\mu\le r<q$ holds by \eqref{uppermu}, while $I_W(s\bar u)\to-\infty$ 
is needed only for a fixed $\bar u$ with $\intR h|\bar u|^r\,dx>0$, 
and it is proved directly in Remark \ref{importantelambda}. 
Finally, the boundedness of $h$ is needed for the growth 
condition \cite[$(g_1)$]{CandelaSalvatoreSportelli2022}, 
on which the $L^\infty$ estimates of \cite[Lemma 5.6 and Proposition 6.3]{CandelaSalvatoreSportelli2022} 
and the $(wCPS)$ condition on bounded domains \cite[Proposition 5.2]{CandelaSalvatoreSportelli2022} rely. 
This is why, in Section \ref{approximation}, Theorem \ref{pbcoercivo} 
is applied with $h$ replaced by its truncations $h_\e = \min\{h,1/\e\}$.
\end{remark}

\begin{remark}
In \cite{CandelaSalvatoreSportelli2022} the assumptions on the potential 
are slightly different; namely, Theorem \ref{pbcoercivo} is proved for a potential $W:\RN\to \R$ satisfying
\begin{itemize}
\item[$\boldsymbol{(W_1')}$] $W$ is measurable and $\essinf_{x\in\RN}W(x)>0$;
\item[$\boldsymbol{(W_2')}$] $\displaystyle\lim_{|x|\to+\infty}\int_{B_1(x)}\frac{1}{W(y)}\, dy=0$;
\item[$\boldsymbol{(W_3')}$] for any $\rho>0$ there exists $C_\rho>0$ such 
that $\displaystyle\esssup_{|x|\le\rho}W(x)\le C_\rho$.
\end{itemize}
Assumption $\boldsymbol{(W_2')}$ ensures the compact embedding 
\eqref{ce} (see \cite[Theorem 3.1]{BenciFortunato}). 
Clearly, $\boldsymbol{(W_1)}$ implies $\boldsymbol{(W_1')}$ 
and $\boldsymbol{(W_3')}$, since $W$ is continuous, and the 
coercivity assumption $\boldsymbol{(W_2)}$ implies $\boldsymbol{(W_2')}$; 
we assume it for simplicity, since it is sufficient for our approximation scheme.
\end{remark}

In what follows we outline the main steps of the proof 
of Theorem \ref{pbcoercivo} under assumptions $\boldsymbol{(W_1)}$--$\boldsymbol{(W_2)}$, 
$\boldsymbol{(A_0)}$--$\boldsymbol{(A_4)}$, $\boldsymbol{(f_0)}$--$\boldsymbol{(f_1)}$,
\eqref{uppermu} and $h\in L^\infty(\RN)$ (for full details, see \cite{CandelaSalvatoreSportelli2022}).

For each $k\in\mathbb N$ we introduce the approximating quasilinear problem
\beq\label{pbapproxW}
\left\{\begin{aligned} &-{\rm div}\left(A(x, u)|\nabla u|^{p-2}\nabla u\right)
+\frac 1 p A_t(x, u)|\nabla u|^p+W(x)|u|^{p-2}u\\
&\qquad\qquad=\lambda h(x)|u|^{r-2}u+g(x)|u|^{q-2}u\qquad\mbox{in}\ B_k,\\
&u=0\qquad\mbox{on}\ \partial B_k.\end{aligned}\right.
\eeq
Let $X_{B_k}:=W^{1, p}_{0}(B_k)\cap L^\infty(B_k)$ and consider
\[
I_k: u\in X_{B_k} \mapsto I_k(u):=I_{W}(u)\in\R,
\]
where each $u\in X_{B_k}$ is extended by zero outside $B_k$; that is, $I_k$ 
is the restriction of $I_W$ to functions supported in $\overline{B_k}$.

For the abstract setting of this problem, we consider 
$(Z, \|\cdot\|_Z)$ Banach space with dual $(Z', \|\cdot\|_{Z'})$, 
another Banach space $(Y, \|\cdot\|_Y)$ such that $Z\hookrightarrow Y$ continuously,
and a functional $J \in C^{1}(Z,\mathbb{R})$.

\begin{definition}
A sequence $(u_n)_n\subset Z$ is a Cerami--Palais--Smale sequence 
at level $\mathfrak c\in\R$, briefly $(CPS)_{\mathfrak c}$-sequence, if
\[
J(u_n) \to\mathfrak c\quad\mbox{and}\quad \|dJ(u_n)\|_{Z'}(1+\|u_n\|_Z)\to0\qquad\mbox{as } n\to+\infty.
\]
\end{definition}

Since a $(CPS)_{\mathfrak c}$-sequence may be unbounded in $Z$ 
while converging with respect to $\|\cdot\|_Y$, 
the classical Cerami--Palais--Smale condition can be weakened in a suitable way.

\begin{definition}
The functional $J$ satisfies the weak Cerami--Palais--Smale 
condition at level $\mathfrak c$, briefly $(wCPS)_{\mathfrak c}$,
 if for every $(CPS)_{\mathfrak c}$-sequence $(u_n)_n\subset Z$ there exists $u\in Z$ such that
\begin{itemize}
\item[(i)] $\displaystyle \lim_{n\to+\infty}\|u_n-u\|_Y=0$ (up to subsequences);
\item[(ii)] $J(u)=\mathfrak c$ and $dJ(u)=0$.
\end{itemize}
\end{definition}

Then a variant of the Mountain Pass Theorem
can be stated (see \cite[Theorem 1.7]{CandelaPalmieri2009I} 
or \cite[Theorem 2.2]{CandelaSalvatore2020}).

\begin{theorem}[Mountain Pass Theorem]\label{MP}
Let $J \in C^{1}(Z,\mathbb{R})$ be such that $J(0)=0$ 
and $(wCPS)_{\mathfrak c}$ holds at every level $\mathfrak c\in\R$. 
Moreover, assume that there exist two constants $\rho, \alpha^{*} > 0$ and a point $e \in Z$ such that
\[
u \in Z,\ \|u\|_{Y} = \rho \ \Longrightarrow\ J(u) \geq \alpha^{*},
\qquad
\|e\|_{Y} > \rho \quad \text{and} \quad J(e) < \alpha^{*}.
\]
Then $J$ has a critical point $u_{Z} \in Z$ such that
\[
J(u_{Z}) = \inf_{\gamma \in \Gamma} \ \sup_{s \in [0,1]} J(\gamma(s))
\ \geq\ \alpha^{*},
\]
where
\[
\Gamma = \left\{ \gamma \in C([0,1], Z) : \gamma(0) = 0,\ \gamma(1) = e \right\}.
\]
\end{theorem}

We also recall the following classical result (also known as the weak Brezis--Lieb Lemma).

\begin{lemma}[Scheff\'e's Lemma, see \cite{Sch}]\label{lem:scheffe}
Let $(\Phi_k)_k \subset L^1(\RN)$ and $\Phi\in L^1(\RN)$ be such that 
$\Phi_k \ge 0$, $\Phi \ge 0$ a.e. in $\RN$. If
\[
\Phi_k \to \Phi \quad \text{a.e. in } \RN
\qquad\text{and}\qquad
\intR \Phi_k \, dx \to \intR \Phi \, dx ,
\]
then $\Phi_k \to \Phi$ in $L^1(\RN)$.
\end{lemma}

Applying Theorem \ref{MP} to $J=I_k$ with $Z=X_{B_k}$ and $Y=W^{1,p}_0(B_k)$, 
and verifying its assumptions as in \cite{CandelaSalvatoreSportelli2022}, 
one obtains that, for every $k\ge k_0$ (with $k_0$ as below), there exists a nontrivial weak bounded
solution $u_k$ of the approximating problem \eqref{pbapproxW}.
Extending each $u_k$ by zero outside $B_k$, we obtain a sequence $(u_k)_k\subset X_W$. 
Moreover, there exist $\alpha^*>0$ and $\alpha^{**}>0$, both independent of $k$, such that
\beq\label{livelliW}
\alpha^*\leq I_W(u_k)\leq \alpha^{**}, 
\qquad\mbox{with}\quad \alpha^{**}:=\sup_{s\geq 0}I_W(s \bar u),
\eeq
where $\bar u\in C^\infty_c(\RN)$ is a fixed nonnegative function such 
that $\int_{\RN} h|\bar u|^r\, dx>0$ (recall that $h\not\equiv 0$), 
and $k_0\in\N$ is such that $\supp\bar u\subset B_{k_0}$. 
Indeed, $\alpha^{**}<+\infty$ and $I_W(s\bar u)\to-\infty$ 
as $s\to+\infty$ (see Remark \ref{importantelambda}), 
so that $e:=\bar s\bar u$, with $\bar s>0$ large enough, 
satisfies the assumptions of Theorem \ref{MP}, and the path $s\mapsto s\,e$ 
gives the upper bound in \eqref{livelliW}.
Then, the proof of Theorem \ref{pbcoercivo} consists of the following steps:
\begin{itemize}
\item[(i)] $\|u_k\|_{X_W}\leq M_0$ for all $k\ge k_0$;
\item[(ii)] $u_k\to u_\infty$ strongly in $W^{1, p}(B_R)$ for all $R\geq 1$;
\item[(iii)] $u_\infty\in L^\infty(\RN)$;
\item[(iv)] $u_\infty\in X_W$ is a nontrivial critical point of $I_W$ 
and $\alpha^*\le I_W(u_\infty)\le \alpha^{**}$.
\end{itemize}
Hence, $u_\infty\in X_W$ is the required nontrivial bounded solution of \eqref{pbaux}.

Steps (i)--(iii) and the fact that $u_\infty$ is a nontrivial critical 
point of $I_W$ are proved in \cite[Section 6]{CandelaSalvatoreSportelli2022}. 
Since the level estimate in (iv) is not stated there, and it is essential 
in Section \ref{approximation}, let us prove it. 
By (i), \eqref{ce} and \eqref{ce1}, up to a subsequence $u_k\weakto u_\infty$ 
weakly in $W^{1,p}_W(\RN)$ and $u_k\to u_\infty$ in $L^\ell(\RN)$ for all $\ell\in[p,p^*)$; 
moreover, by (ii) and a diagonal argument, $u_k\to u_\infty$ and 
$\nabla u_k\to\nabla u_\infty$ a.e. in $\RN$. 
Since $h\in L^{\hexp}(\RN)$, the functionals $u\mapsto\intR h|u|^r\,dx$ 
and $u\mapsto \intR g|u|^q\,dx$ are weakly continuous on $W^{1,p}_W(\RN)$ 
(the latter by \eqref{ce}), hence $\intR h|u_k|^r\,dx\to\intR h|u_\infty|^r\,dx$ 
and $\intR g|u_k|^q\,dx\to\intR g|u_\infty|^q\,dx$. Set
\[
\Phi_k:=\left(A(x,u_k)+\frac1p A_t(x,u_k)u_k\right)|\nabla u_k|^p+W(x)|u_k|^p,
\]
and define $\Phi_\infty$ analogously with $u_\infty$ in place of $u_k$. 
By $\boldsymbol{(A_2)}$ and $\boldsymbol{(A_4)}$ we have 
\[
\Phi_k\ge\kappa_0\left(|\nabla u_k|^p+W|u_k|^p\right)\ge0,
\qquad \kappa_0:=\min\left\{\frac{\alpha_2\alpha_0}{p}, 1\right\},
\] 
and $\Phi_k\to\Phi_\infty$ a.e. in $\RN$ by $\boldsymbol{(A_0)}$. 
Moreover, since $\langle dI_k(u_k),u_k\rangle=0$ for all $k$ 
and $\langle dI_W(u_\infty),u_\infty\rangle=0$,
\[
\begin{aligned}
\intR\Phi_k\,dx&=\lambda\intR h|u_k|^r\,dx+\intR g|u_k|^q\,dx\\
&\quad\longrightarrow\lambda\intR h|u_\infty|^r\,dx+\intR g|u_\infty|^q\,dx
=\intR\Phi_\infty\,dx.
\end{aligned}
\]
Hence, by Scheff\'e's Lemma (Lemma \ref{lem:scheffe}), 
$\Phi_k\to\Phi_\infty$ in $L^1(\RN)$. In particular, for every $\delta>0$ 
there exists $R>0$ such that $\int_{B_R^c}\left(|\nabla u_k|^p+W|u_k|^p\right)dx\le\delta$ 
for all $k$ large, which, together with (ii), gives $u_k\to u_\infty$ in $W^{1,p}_W(\RN)$. 
Then, by (i), $\boldsymbol{(A_1)}$ and the Dominated Convergence Theorem, 
$\intR A(x,u_k)|\nabla u_k|^p\,dx\to\intR A(x,u_\infty)|\nabla u_\infty|^p\,dx$, 
so that $I_W(u_k)\to I_W(u_\infty)$, and (iv) follows from \eqref{livelliW}.

\begin{remark}\label{importantelambda}
The existence of $u_\infty\in X_W$ does not depend on the choice of $\lambda$. 
However, if $\lambda$ is sufficiently large, it is possible to estimate $\alpha^{**}$. 
To this aim, let
\beq\label{SV}
\mathcal S_V:=\inf_{u\in W^{1,p}(\RN)\setminus\{0\}}\frac{\|u\|_V^p}{|u|_q^p}>0
\eeq
be the best constant of the embedding of $(W^{1,p}(\RN),\|\cdot\|_V)$ into $L^q(\RN)$, and set
\beq\label{livcrit}
\mathfrak c^*:=\left(\frac{1}{\mu-\alpha_1}-\frac 1 q\right)
\left(\kappa_0\,\mathcal S_V g_\infty^{-\frac p q}\right)^{\frac{q}{q-p}}
\eeq
with $g_\infty$ as in \eqref{ginf} (and the convention $\mathfrak c^*=+\infty$ if $g_\infty=0$). Note that $\mathfrak c^*>0$, 
since $\mu-\alpha_1<\mu\le r<q$, and that $\mathfrak c^*$ does not depend on $\lambda$. 
Moreover, if $\boldsymbol{(A_3)}$ holds with constants $\mu$ and $\alpha_1$, then it holds also with 
$\mu'>\mu$ and $\alpha_1+\mu'-\mu$: thus $\mathfrak c^*$ depends on these constants 
only through the difference $\mu-\alpha_1$, which is not affected by this change. 
The value $\mathfrak c^*$ is a compactness threshold: 
below it, the loss of compactness can be excluded (see Section \ref{approximation}). 
We prove that, for $\lambda$ sufficiently large,
\beq\label{stimaimportante}
\alpha^{**}<\mathfrak c^*.
\eeq
To this aim,
first, we claim that
\beq\label{omo}
A(x, st)\leq s^{\alpha_2-p}A(x, t)\quad\mbox{for a.e. } x\in\RN \mbox{ and for all } t\in\R,\ s\in (0, 1].
\eeq
Indeed, by $\boldsymbol{(A_4)}$,
\[
\frac{d}{d\theta}A(x, \theta t)=A_t(x, \theta t)\, t 
\geq \frac{\alpha_2-p}{\theta}\, A(x, \theta t)\qquad\mbox{for all } \theta\in(0,1],
\]
so that, from $\boldsymbol{(A_2)}$, integrating on $[s,1]$ we obtain
\[
\log\frac{A(x, t)}{A(x, st)}=
\int_s^1\frac{\frac{d}{d\theta}A(x, \theta t)}{A(x, \theta t)}\, d\theta 
\geq (\alpha_2-p)\int_s^1 \frac{d\theta}{\theta}=(p-\alpha_2)\log s,
\]
which gives \eqref{omo}.
Similarly, by $\boldsymbol{(A_3)}$ we have 
$A_t(x,\theta t)\,t\le (\mu-p-\alpha_1)\frac{A(x,\theta t)}{\theta}$ for $\theta>0$, and integrating on $[1,s]$ we get
\beq\label{omo2}
A(x, st)\leq s^{\mu-p-\alpha_1}A(x, t)\quad\mbox{for a.e. } x\in\RN \mbox{ and for all } t\in\R,\ s\geq 1.
\eeq
Now, let
\[
\mathcal A:=\frac 1 p\intR A(x, \bar u)|\nabla\bar u|^p\, dx+\frac 1 p\intR W(x)|\bar u|^p\, dx,\qquad
 \mathcal B:=\frac 1 r\intR h(x)|\bar u|^r\, dx.
\]
By \eqref{omo}, \eqref{omo2}, $\boldsymbol{(f_1)}$ and \eqref{alfa12} 
(which gives $s^p\le s^{\alpha_2}$ if $s\in[0,1]$ and $s^p\le s^{\mu-\alpha_1}$ if $s\ge 1$), we have
\[
I_W(s\bar u)\leq \mathcal A\left(s^{\alpha_2}+s^{\mu-\alpha_1}\right)-\lambda\mathcal B\, s^r\qquad\mbox{for all } s\geq 0.
\]
In particular 
\[
I_W(s\bar u)\to-\infty \quad \hbox{as $s\to+\infty$,}
\]
since from \eqref{alfa12} and \eqref{uppermu} we have that 
\[
\mu-\alpha_1<\mu\le r\quad \hbox{and}\quad 0<\alpha_2\le p\le\mu-\alpha_1<r.
\] 
For $0<\sigma<r$ and $c>0$, an elementary computation gives
\beq\label{elem}
\max_{s\ge0}\left(\mathcal A\,s^\sigma-c\,s^r\right)=\frac{r-\sigma}{r}\,
\mathcal A\left(\frac{\sigma \mathcal A}{rc}\right)^{\frac{\sigma}{r-\sigma}},
\eeq
the maximum being attained at $s=\left(\frac{\sigma \mathcal A}{rc}\right)^{\frac{1}{r-\sigma}}$. 
Hence, writing $\lambda\mathcal B\,s^r=\frac{\lambda\mathcal B}2s^r+\frac{\lambda\mathcal B}2 s^r$ 
and applying \eqref{elem} with $c=\frac{\lambda\mathcal B}{2}$ and $\sigma\in\{\alpha_2,\mu-\alpha_1\}$, we get
\beq\label{stimaalfa}
\alpha^{**}\leq \sum_{\sigma\in\{\alpha_2,\,\mu-\alpha_1\}}\frac{r-\sigma}{r}\,
\mathcal A\left(\frac{2\sigma\mathcal A}{r\lambda\mathcal B}\right)^{\frac{\sigma}{r-\sigma}}.
\eeq
Each term on the right-hand side of \eqref{stimaalfa} is smaller than 
$\frac{\mathfrak c^*}{2}$ if and only if
\[
\lambda>\frac{2\sigma\mathcal A}{r\mathcal B}\left(\frac{2(r-\sigma)\mathcal A}{r\,\mathfrak c^*}\right)^{\frac{r-\sigma}{\sigma}}.
\] 
Therefore, \eqref{stimaimportante} holds for every $\lambda>\lambda^*$, where
\beq\label{lambdastar}
\lambda^*:=\max_{\sigma\in\{\alpha_2,\,\mu-\alpha_1\}}\ \frac{2\sigma\mathcal A}{r\mathcal B}
\left(\frac{2(r-\sigma)\mathcal A}{r\,\mathfrak c^*}\right)^{\frac{r-\sigma}{\sigma}}
\eeq
(with $\lambda^*:=0$ if $g_\infty=0$, i.e., if $\mathfrak c^*=+\infty$). 
Note that $\lambda^*$ depends only on $p$, $q$, $r$, $\alpha_0$, $\alpha_1$, $\alpha_2$, $\mu$, $\mathcal S_V$, 
$g_\infty$ and, through $\mathcal A$ and $\mathcal B$, on the fixed function $\bar u$ and on $A$, $W$, $h$.
\end{remark}


\section{Approximation of problem \texorpdfstring{\eqref{pb0bis}}{(1.8)} 
and proof of Theorem \texorpdfstring{\ref{main}}{1.1}}\label{approximation}

In this section we turn to our original problem \eqref{pb0bis}, that is, 
we look for a nontrivial solution $u\in X$ of \eqref{pb0bis}, 
where the potential $V$ satisfies $\boldsymbol{(V_1)}$--$\boldsymbol{(V_3)}$.
The associated functional is $I_V:X\to\R$ defined in \eqref{funz}, 
with $F(x,t)=\frac\lambda r h(x)|t|^r+\frac 1q g(x)|t|^q$, i.e.,
\[\begin{split}
I_V(u)\ =\ &\frac 1 p\int_{\R^N} A(x, u)|\nabla u|^p dx
+\frac 1 p \int_{\R^N} V(x) |u|^p dx
- \frac{\lambda}{r}\int_{\R^N}h(x)|u|^r dx \\
&- \frac 1 q \intR g(x)|u|^q dx.
\end{split}
\]
The continuous embedding \eqref{ce1} holds also for $W^{1,p}(\RN)$, 
but the compact embedding \eqref{ce} does not. 
In what follows, $\mathcal S>0$ denotes the Sobolev constant, i.e.,
\beq\label{Sob}
\intR|\nabla u|^p\, dx\geq \mathcal S\ |u|_{p^*}^p\qquad\mbox{for all } u\in W^{1,p}(\RN).
\eeq
Let $W$ be a potential satisfying $\boldsymbol{(W_1)}$ and $\boldsymbol{(W_2)}$.
Since $h$ may be unbounded, for $\e\in(0,1]$ we also consider the truncations
\[
h_\e:=\min\left\{h,\frac1\e\right\}\in L^{\hexp}(\RN)\cap L^\infty(\RN),
\]
which satisfy
\beq\label{hepsprop}
\left\{\begin{array}{l}
h_1(x)\le h_\e(x)\le h(x)\quad \mbox{ for a.e. $x \in \RN$,}\\
(h_\e(x)-M)^+ \le (h(x)-M)^+\quad 
\mbox{ for a.e. $x \in \RN$ and for all $M>0$,}\\
|h-h_\e|_{\hexp}\to0\ \ \mbox{as } \e\to0^+,
\end{array}\right.
\eeq
the last property following from the Dominated Convergence Theorem. 
Note also that $\{h_1>0\}=\{h>0\}$. 

\begin{remark}
The choice of the truncation level $1/\e$ is only for convenience: 
any level $T(\e)$, nonincreasing in $\e$ and such that $T(\e)\to+\infty$ 
as $\e\to0^+$, would do. Indeed, only \eqref{hepsprop} 
and the boundedness of $h_\e$ are used in what follows, 
and no relation between the rate at which $\e W$ vanishes 
and the truncation level is needed.
\end{remark}

Now, we introduce a new functional, obtained by adding 
the coercive potential $\e W(x)$ as a perturbation and by replacing $h$ with $h_\e$:
\beq\label{funzpert}
\begin{aligned}
I_\e(u)&:=\frac 1 p\intR A(x, u)|\nabla u|^p\, dx
 +\frac 1 p\intR \left(V(x)+\e W(x)\right)|u|^p\, dx\\
&\quad -\frac\lambda r\intR h_\e(x)|u|^{r}\, dx-\frac 1 q\intR g(x)|u|^q\, dx.
\end{aligned}
\eeq
The critical points of the functional \eqref{funzpert} 
are weak solutions of the approximating problem
\beq\label{pbapprox}
\begin{aligned}
&-{\rm div}\left(A(x, u)|\nabla u|^{p-2}\nabla u\right)+\frac 1 p A_t (x, u)|\nabla u|^p+(V(x)+\e W(x))|u|^{p-2}u\\
&\phantom{-{\rm div}\left(A(x, u)|\nabla u|^{p-2}\nabla u\right)+}
=\lambda h_\e(x)|u|^{r-2}u+g(x)|u|^{q-2}u\quad\mbox{in}\ \RN.
\end{aligned}
\eeq
For every $\e\in(0,1]$, the potential $V+\e W$ satisfies $\boldsymbol{(W_1)}$ and 
$\boldsymbol{(W_2)}$; moreover, $W^{1,p}_{V+\e W}(\RN)=W^{1,p}_W(\RN)$ since $V$ 
is bounded, and $h_\e$ satisfies $\boldsymbol{(f_0)}$ 
(recall that $h_\e\not\equiv0$ since $\{h_\e>0\}=\{h>0\}$) and is bounded. 
Hence, by Theorem \ref{pbcoercivo}, for every $\e\in(0,1]$ 
the functional \eqref{funzpert} has a nontrivial critical point $u_\e\in X_{W}$.

\begin{lemma}\label{lemmalivelli}
There exist $\alpha^*>0$ and $\alpha^{**}>0$, independent of $\e\in(0,1]$, 
such that
\beq\label{stimaimportantefunzionale}
0<\alpha^*\leq I_\e(u_\e)\leq\alpha^{**}\qquad\mbox{for all }\e\in (0,1].
\eeq
Moreover, $\alpha^{**}<\mathfrak c^*$ for all $\lambda>\lambda^*$, 
where $\lambda^*$ is given by \eqref{lambdastar} with $W$ replaced by $V+W$ and 
$h$ replaced by $h_1$ in the definitions of $\mathcal A$ and $\mathcal B$ 
(for the fixed choice of $W$ and $\bar u$).
\end{lemma}

\begin{proof}
The constants $\alpha^*$, $\alpha^{**}$ here play the role of those in \eqref{livelliW}, 
but they are defined below for the whole family $(I_\e)_\e$. 
For $u\in X_W$ let 
\[
\|u\|_\e^p:=\intR|\nabla u|^p\, dx+\intR(V+\e W)|u|^p\, dx\geq \|u\|_V^p.
\]
From $\boldsymbol{(A_2)}$, $\boldsymbol{(f_0)}$--$\boldsymbol{(f_1)}$, 
$|h_\e|_{\hexp}\le |h|_{\hexp}$, H\"older's inequality and \eqref{ce1},
it follows that
\[
\begin{aligned}
I_\e(u)&\geq \frac{\min\{\alpha_0, 1\}}{p}\|u\|_\e^p - 
\frac\lambda r |h|_{\hexp} |u|_{p^*}^r-\frac 1q |g|_\infty |u|_q^q\\
&\geq \frac{\min\{\alpha_0, 1\}}{p}\|u\|_\e^p - C_1\lambda \|u\|_\e^r-C_2\|u\|_\e^q,
\end{aligned}
\]
with $C_1, C_2>0$ independent of $\e$. 
Since $p<r<q$, there exist $\rho>0$ and 
$\alpha^*>0$, independent of $\e$, such that 
$I_\e(u)\geq\alpha^*$ if $\|u\|_\e=\rho$. 
Moreover, since $\e\le 1$ and $h_\e\ge h_1$, 
we have $I_\e(s\bar u)\le I_1(s\bar u)$ and 
$\|s\bar u\|_\e\ge\|s\bar u\|_V$ for all $s\ge0$; 
thus, by Remark \ref{importantelambda} applied to $I_1$, 
we can fix $\bar s>0$, independent of $\e$, such that $e:=\bar s\bar u$ 
satisfies $\|e\|_\e>\rho$ and $I_\e(e)<\alpha^*$ for all $\e\in(0,1]$. 
Therefore, the mountain pass levels found in Section \ref{coercivo} 
(with $W$ replaced by $V+\e W$ and $Y = W^{1,p}_0(B_k)$ 
equipped with $\|\cdot\|_\e$) are not smaller than $\alpha^*$, 
and so is $I_\e(u_\e)$ by (iv). 
On the other hand, the upper bound in \eqref{stimaimportantefunzionale} 
holds with $\displaystyle\alpha^{**}:=\sup_{s\ge 0}I_1(s\bar u)$, 
where $\bar u$ is chosen as in \eqref{livelliW} (note that $I_1$ 
is the functional $I_W$ with $W$ replaced by $V+W$ and $h$ replaced 
by $h_1$, and that $\intR h_1|\bar u|^r\,dx>0$). 
Finally, Remark \ref{importantelambda} applied with 
the potential $V+W$ and with $h_1$ in place of $h$ 
gives $\alpha^{**}<\mathfrak c^*$ for $\lambda>\lambda^*$.
\end{proof}

We now consider the family $(u_\e)_\e$. We aim to show that, as $\e\to 0^+$, 
$u_\e\to u_0$ in $W^{1,p}(\RN)$ (up to subsequences), 
where $u_0\in X$ is a nontrivial solution of \eqref{pb0bis}. 
This is a consequence of the following proposition.

\begin{proposition}\label{importante}
Let $\lambda>0$ be fixed, $\e_n\to 0^+$ as $n\to +\infty$, 
and let $(u_n)_n\subset X_W$ be a sequence such that
each $u_n$ is a weak solution of \eqref{pbapprox} 
with $\e=\e_n$, and
\[
I_{\e_n}(u_n)\to \mathfrak c\in (0, \mathfrak c^*).
\]
Then, up to a subsequence, $u_n\to u_0$ in $W^{1,p}(\RN)$, 
where $u_0\in X\setminus\{0\}$ is a critical point of $I_V$ 
(hence a nontrivial weak bounded solution of \eqref{pb0bis}) 
and $I_V(u_0)=\mathfrak c$.
\end{proposition}

\begin{proof}
Throughout the proof, we set $h_n:=h_{\e_n}$, 
and $C$ denotes positive constants independent of $n$ 
(and of $\delta$, when $\delta$ appears), 
which may change from line to line. We divide the proof into several steps.
\smallskip

\noindent{\bf Step 1:} {\it $(u_n)_n$ is bounded in $W^{1,p}(\RN)$ and 
$\left(\e_n\intR W|u_n|^p\, dx\right)_n$ is bounded.}\\
From \eqref{funzpert} with $\e=\e_n$, we have
\begin{equation}\label{Jun}
\begin{split}
I_{\e_n}(u_n)\ =\ &\frac 1 p\int_{\mathbb R^N} A(x, u_n)|\nabla u_n|^p\, dx
+\frac 1 p \int_{\mathbb R^N} (V(x)+\e_n W(x)) |u_n|^p\, dx\\
& -\frac\lambda r\int_{\mathbb R^N} h_n(x)|u_n|^r\, dx
-\frac 1 q\intR g(x)|u_n|^q\, dx=\mathfrak c+o_n(1)
\end{split}
\end{equation}
and also
\begin{equation}\label{J'un}
\begin{split}
\langle dI_{\e_n}(u_n), u_n\rangle\ =\
&\int_{\mathbb R^N} A(x, u_n)|\nabla u_n|^{p}\, dx+
\frac 1 p\int_{\mathbb R^N}A_t (x, u_n)u_n |\nabla u_n|^{p}\, dx\\
&+ \int_{\mathbb R^N} (V(x)+\e_n W(x)) |u_n|^p\, dx 
-\lambda\int_{\mathbb R^N} h_n(x)|u_n|^{r}\, dx\\
&-\intR g(x)|u_n|^{q}\, dx\ =\ 0.
\end{split}\end{equation}
By $\boldsymbol{(A_2)}$, $\boldsymbol{(A_3)}$ and \eqref{uppermu} 
we have $(r-p)A(x,t)-A_t(x,t)t\ge \alpha_1 A(x,t)$; 
hence, again from $\boldsymbol{(A_2)}$ and $\boldsymbol{(f_1)}$ 
(recall that $p<r<q$), we have that
\[
\begin{aligned}
\mathfrak c +o_n(1)\ =\
&I_{\e_n}(u_n)-\frac 1 r\langle dI_{\e_n}(u_n), u_n\rangle\\
=\ &\frac{1}{ pr}\int_{\mathbb R^N}\left((r-p)A(x, u_n)
-A_t(x, u_n)u_n\right)|\nabla u_n|^p\, dx\\
&+\left(\frac{1}{p}-\frac 1 r\right)\int_{\mathbb R^N}(V(x)+\e_n W(x))|u_n|^p\, dx\\
&+\left(\frac 1 r -\frac 1 q\right)\intR g(x)|u_n|^q\, dx\\
\geq\ &\frac{\alpha_1\alpha_0}{p r}\int_{\mathbb R^N}|\nabla u_n|^p\, dx
+\left(\frac{1}{p}-\frac 1 r\right)\int_{\mathbb R^N}(V(x)+\e_nW(x))|u_n|^p\, dx\\
\geq\ &C\left(\|u_n\|^p_V+\e_n\intR W|u_n|^p\, dx\right),
\end{aligned}
\]
which proves Step 1. Therefore, up to a subsequence, we have
\begin{eqnarray}
\label{weaklyW}
&&u_n \rightharpoonup u_0\quad\mbox{weakly in}\ W^{1,p}(\RN),\\
\nonumber
&&u_n \rightharpoonup u_0\quad\mbox{weakly in}\ L^\ell(\RN)\ 
\mbox{for all}\ p\leq \ell\leq p^*, \\
\label{ae}
&&u_n \rightarrow u_0\quad\mbox{a.e. in}\ \RN,
\end{eqnarray}
and, by \eqref{ce1}, there exists $K>0$ such that
\beq\label{K}
|u_n|_\ell\le K\quad\mbox{for all } n\in\N \mbox{ and } \ell\in[p, p^*].
\eeq

\noindent{\bf Step 2:} {\it $|u_n|_\infty \leq C$ for all $n\in\N$.}\\
We use a Brezis--Kato type argument followed by a Moser iteration scheme. 
For $\beta\geq1$ and $L>0$, let $u_{L, n}:=\min\{|u_n|, L\}$,
\[
\varphi_{L, n}:=u_n\, u_{L, n}^{p(\beta-1)}\qquad\mbox{and}\qquad w_{L, n}:=u_n\, u_{L, n}^{\beta-1}.
\]
Since $u_n\in X_W$, by the previous definitions it is easy to see that $\varphi_{L, n}\in X_W$,
\[
\nabla\varphi_{L, n}=\left\{\begin{aligned}&(p(\beta-1)+1)|u_n|^{p(\beta-1)}\nabla u_n\quad
 &\mbox{if}\ |u_n|\leq L,\\
 & L^{p(\beta-1)}\nabla u_n\quad &\mbox{if}\ |u_n|>L,\end{aligned}\right.
\]
and 
\[
\nabla w_{L, n}=\left\{\begin{aligned}&\beta|u_n|^{\beta-1}\nabla u_n\quad &\mbox{if}\ |u_n|\leq L,\\
 & L^{\beta-1}\nabla u_n\quad &\mbox{if}\ |u_n|>L.\end{aligned}\right.
\]
Since $u_n$ is a weak solution of \eqref{pbapprox} with $\e=\e_n$, 
for every $\varphi\in X_W$ we have
\beq\label{a}\begin{aligned}
0&=\underbrace{\intR A(x, u_n)|\nabla u_n|^{p-2}\nabla u_n\cdot\nabla\varphi\, dx
+\frac 1 p\intR A_t(x, u_n)\varphi|\nabla u_n|^p\, dx}_{(I)}\\
&\quad+\underbrace{\intR(V(x)+\e_n W(x))|u_n|^{p-2}u_n\varphi\, dx}_{(II)}\\
&\quad -\underbrace{\lambda\intR h_n(x)|u_n|^{r-2}u_n\varphi\, dx}_{(III)} 
-\underbrace{\intR g(x)|u_n|^{q-2}u_n\varphi\, dx}_{(IV)}.
\end{aligned}\eeq
We take $\varphi=\varphi_{L, n}$ in \eqref{a} and we estimate the various terms. 
Since $p(\beta-1)+1\ge 1$, by $\boldsymbol{(A_4)}$ and $\boldsymbol{(A_2)}$ we have
\[
\begin{aligned} (I)&\geq \frac 1 p \int_{\{|u_n|\leq L\}} \left(pA(x, u_n)
+A_t(x, u_n)u_n\right)|u_n|^{p(\beta-1)}|\nabla u_n|^p\, dx\\
&\quad+\frac{L^{p(\beta-1)}}{p}\int_{\{|u_n|>L\}} \left(pA(x, u_n)
+A_t(x, u_n)u_n\right)|\nabla u_n|^p\, dx\\
&\geq \frac{\alpha_2\alpha_0}{p}\left(\int_{\{|u_n|\leq L\}} |u_n|^{p(\beta-1)}|\nabla u_n|^p\, dx
+L^{p(\beta-1)}\int_{\{|u_n|> L\}} |\nabla u_n|^p\, dx\right)\\
&\geq \frac{\alpha_2\alpha_0}{p\beta^p }\intR |\nabla w_{L, n}|^p\, dx,
\end{aligned}
\]
hence, by \eqref{Sob},
\beq\label{stimaI}
(I)\geq \frac{\alpha_2\alpha_0\mathcal S}{p\beta^p } |w_{L, n}|_{p^*}^p.
\eeq
Moreover, by $\boldsymbol{(V_2)}$ and $\boldsymbol{(W_1)}$,
\beq\label{stimaII}
(II)=\intR (V+\e_n W)|w_{L,n}|^p\, dx\geq m |w_{L, n}|_p^p.
\eeq
Note also that 
\[
|u_n|^{r-2}u_n\varphi_{L, n}=|u_n|^{r-p}|w_{L,n}|^p,
\ \ |u_n|^{q-2}u_n\varphi_{L, n}=|u_n|^{q-p}|w_{L,n}|^p, \ \ 
|w_{L,n}|\le |u_n|^\beta.
\]
Finally, let
\[
\alpha^\sharp:=\frac{p\, p^*}{p^*-(q-p)}\in (p, p^*),
\]
so that, by H\"older's inequality and \eqref{K},
\beq\label{stimaq}
\intR |u_n|^{q-p}|w_{L,n}|^p\, dx\leq |u_n|_{p^*}^{q-p} |w_{L, n}|_{\alpha^\sharp}^p
\leq K^{q-p} |w_{L, n}|_{\alpha^\sharp}^p.
\eeq
\smallskip

\noindent{\it Step 2a: there exists $\ell_0>p^*$ such that 
$|u_n|_{\ell_0}\leq C$ for all $n\in\N$.}
Let $\bar\beta:=\frac{p^*}{\alpha^\sharp}>1$ and take 
$\beta=\bar\beta$. For $M>0$ we split $h_n=\underline h_n+\overline h_n$, 
with 
\[
\underline h_n:=\min\{h_n, M\}\le M\quad
\hbox{and}\quad 
\overline h_n:=(h_n-M)^+; 
\]
by \eqref{hepsprop}, $\overline h_n\le h^M:=(h-M)^+$. 
Since $h\in L^{\hexp}(\RN)$ with $\hexp< +\infty$, 
we have $|h^M|_{\hexp}\to 0$ as $M\to+\infty$, 
so we can fix $M$, independent of $n$, so large that
\[
\lambda |h^M|_{\hexp}K^{r-p}\leq \frac{\alpha_2\alpha_0\mathcal S}{2p\bar\beta^p}.
\]
Then, by H\"older's inequality and \eqref{K},
\[
\lambda\intR \overline h_n|u_n|^{r-p}|w_{L,n}|^p\, dx\ \leq\ 
\lambda |h^M|_{\hexp}\ |u_n|_{p^*}^{r-p}\ |w_{L,n}|_{p^*}^p\
\leq\ \frac{\alpha_2\alpha_0\mathcal S}{2p\bar\beta^p} |w_{L,n}|_{p^*}^p.
\]
On the other hand, since $0<r-p<q-p$, there exists $C_M>0$ 
(which depends also on $m$ and $\lambda$) such that 
$\lambda M|t|^{r-p}\le m+C_M|t|^{q-p}$ for all $t\in\R$, so that
\[
\lambda\intR \underline h_n|u_n|^{r-p}|w_{L,n}|^p\, dx\
\leq\ m |w_{L,n}|_p^p+C_M \intR |u_n|^{q-p}|w_{L,n}|^p\, dx.
\]
Plugging these estimates, \eqref{stimaI}, \eqref{stimaII} and \eqref{stimaq} into \eqref{a} 
(note that $|w_{L,n}|_{p^*}< +\infty$, since $|w_{L,n}|\le L^{\beta-1}|u_n|$), we obtain
\[
\frac{\alpha_2\alpha_0\mathcal S}{2p\bar\beta^p} |w_{L,n}|_{p^*}^p\ 
\leq\ \left(|g|_\infty+C_M\right)K^{q-p} |w_{L,n}|_{\alpha^\sharp}^p\
\leq\ C |u_n|_{\alpha^\sharp\bar\beta}^{p\bar\beta}\
=\ C |u_n|_{p^*}^{p\bar\beta}\ \le\ CK^{p\bar\beta}.
\]
Letting $L\to+\infty$, by Fatou's Lemma 
we get $|u_n|_{p^*\bar\beta}\le C$, i.e., 
Step 2a holds with $\ell_0:=p^*\bar\beta>p^*$.
\smallskip

\noindent{\it Step 2b: Moser iteration.}
Let $\beta\geq 1$. By H\"older's inequality and Step 2a,
\[
(III)\le \lambda |h_n|_{\hexp} |u_n|_{\ell_0}^{r-p} |w_{L,n}|_{\tau_1}^p
\le \lambda |h|_{\hexp} |u_n|_{\ell_0}^{r-p} |w_{L,n}|_{\tau_1}^p
\le C |w_{L,n}|_{\tau_1}^p,
\] 
where $\frac{p}{\tau_1}:=\frac{r}{p^*}-\frac{r-p}{\ell_0}$.\\
Since $\ell_0>p^*$, we have $p<\tau_1<p^*$. 
Let $\tau:=\max\{\tau_1, \alpha^\sharp\}\in(p, p^*)$. 
By the interpolation inequality $|w|_\ell\le \max\{|w|_p, |w|_\tau\}$ for $\ell\in[p,\tau]$, 
\eqref{stimaq} and \eqref{stimaI}, dropping $(II)\ge0$ we obtain
\[
\frac{\alpha_2\alpha_0\mathcal S}{p\beta^p } |w_{L, n}|_{p^*}^p
\le C\left(|w_{L,n}|_p^p + |w_{L,n}|_\tau^p\right)
\le C\left(|u_n|_{p\beta}^{p\beta} + |u_n|_{\tau\beta}^{p\beta}\right),
\]
with $C$ independent of $\beta$ and $n$. 
Letting $L\to+\infty$, by Fatou's Lemma and using again 
the interpolation inequality (note that $p\le p\beta\le\tau\beta$), we get
\beq\label{eqstarstar}
|u_n|_{p^*\beta}\leq (C_3\beta^p)^{\frac 1{p\beta}}
\max\left\{|u_n|_p, |u_n|_{\tau\beta}\right\},
\eeq
for a constant $C_3\ge 1$ independent of $\beta$ and $n$, 
provided that the right-hand side is finite.
Let $\beta_0:=\frac{p^*}{\tau}>1$ and, for $k\geq 0$, 
set $\Theta_k:=\max\{|u_n|_p, |u_n|_{\tau\beta_0^k}\}$. 
Applying \eqref{eqstarstar} with $\beta=\beta_0^k$ and 
noting that $p^*\beta_0^k=\tau\beta_0^{k+1}$, we obtain
\[
\Theta_{k+1}\leq C_3^{\frac{1}{p\beta_0^k}}\beta_0^{\frac{k}{\beta_0^k}}\Theta_k
\qquad\mbox{for all } k\ge 0,
\]
where $\Theta_0\le K$ by \eqref{K}; in particular, all the norms involved are finite. 
Iterating, we get
\beq\label{eqstarstarstar}
|u_n|_{\tau\beta_0^{k}}\le \Theta_k\leq C_3^{\Sigma_1}\beta_0^{\Sigma_2}K\qquad\mbox{for all } k\ge 0,
\eeq
with
\[
\Sigma_1:=\sum_{j=0}^{+\infty}\frac{1}{p\beta_0^j}\ <\ +\infty,
\qquad \Sigma_2:=\sum_{j=0}^{+\infty}\frac{j}{ \beta_0^j}\ <\ +\infty.
\]
Since $u_n\in L^p(\RN)\cap L^\infty(\RN)$, 
letting $k\to+\infty$ in \eqref{eqstarstarstar} we deduce that 
\beq\label{bddn}
|u_n|_\infty \leq C_3^{\Sigma_1}\beta_0^{\Sigma_2}K
\qquad \hbox{for all $n\in\N$.}
\eeq
\smallskip

\noindent{\bf Step 3:} {\it $u_0\in X$.}

\noindent By \eqref{ae} and Step 2, $\displaystyle |u_0(x)|=\lim_{n\to+\infty}|u_n(x)|\le C$ for a.e. $x\in\RN$, 
i.e., $u_0\in L^\infty(\RN)$; together with \eqref{weaklyW}, this gives $u_0\in X$.
\smallskip

\noindent{\bf Step 4:} {\it Tightness of $(u_n)_n$: the measures $z_n\,dx$ neither vanish nor split.}

\noindent The embedding of $W^{1,p}(\mathbb R^N)$ into $L^\ell(\mathbb R^N)$, $p\le \ell<p^*$, 
is not compact; to overcome this difficulty we use the Concentration--Compactness 
Principle of P.-L. Lions \cite{Lions1984I, Lions1984II}. 
Let us consider the sequence of measures $z_n\, dx$, where
\beq\label{zn}
z_n:=|\nabla u_n|^p +\left(V(x)+\e_n W(x)\right)|u_n|^p+\lambda h_n(x) |u_n|^r+|u_n|^q.
\eeq
By Step 1, \eqref{K} and H\"older's inequality, the sequence
 $\left(\intR z_n\, dx\right)_n$ is bounded; hence, up to a subsequence,
\[
\lim_{n\to+\infty}\intR z_n\, dx =\Lambda\geq 0.
\]
We remark that, by \eqref{bddn} 
and $\boldsymbol{(A_1)}$, there exists $C_A>0$ such that
\beq\label{CA}
|A(x, t)|+|A_t(x,t)|\le C_A\quad\mbox{for a.e. } x\in\RN \mbox{ and all } |t|\le \sup_{n}|u_n|_\infty;
\eeq
in particular, \eqref{CA} applies with $t=u_n(x)$, with $t=u_0(x)$ and with $t=\theta u_n(x)$, $\theta\in[0,1]$.
\smallskip

\noindent{\it Claim: $\Lambda> 0$.} If, by contradiction, 
$\Lambda=0$, then by \eqref{CA} and $0\le g\le |g|_\infty$, we have that
\[
|I_{\e_n}(u_n)|\le C\intR z_n\, dx\to 0,
\]
which contradicts $\mathfrak c>0$.
\smallskip

\noindent
Since $\Lambda>0$, we can apply the Concentration--Compactness Lemma \cite[Lemma I.1]{Lions1984I} 
to the measures $z_n\,dx$ (normalized by $\intR z_n\,dx$), and deduce that one of the following 
three possibilities occurs (up to a subsequence): vanishing, dichotomy or compactness.
\smallskip

\noindent{\it Vanishing does not occur.} Suppose that for all $R>0$
\[
\sup_{y\in\mathbb R^N}\int_{B_R(y)}z_n\, dx \to 0.
\]
Then, by $\boldsymbol{(V_2)}$, 
\[
\sup_{y\in\RN}\int_{B_1(y)}|u_n|^p\, dx\to 0
\]
and, since $(u_n)_n$ is bounded in $W^{1,p}(\RN)$, by \cite[Lemma I.1]{Lions1984II} 
we get $u_n\to 0$ in $L^t(\RN)$ for all $t\in(p,p^*)$. 
In particular, by $\boldsymbol{(f_1)}$, $\intR g|u_n|^q\,dx\to 0$. 
Moreover, with $h_n=\underline h_n+\overline h_n$ and $h^M$ as in Step 2a, for every $M>0$,
\[
\intR h_n|u_n|^r\, dx\le M |u_n|_r^r+|h^M|_{\hexp}K^r,
\]
and since $|h^M|_{\hexp}\to 0$ as $M\to+\infty$ and $|u_n|_r\to 0$ since $r \in (p,p^*)$, 
we obtain $\intR h_n|u_n|^r\,dx\to 0$. 
Then, by \eqref{J'un}, $\boldsymbol{(A_4)}$ and $\boldsymbol{(A_2)}$,
\[
\begin{aligned}
&\frac{\alpha_2\alpha_0}{p}\intR|\nabla u_n|^p\, dx+\intR(V+\e_nW)|u_n|^p\, dx\\
&\qquad\le \lambda\intR h_n|u_n|^r\,dx+\intR g|u_n|^q\,dx\to0,
\end{aligned}
\]
and so, by \eqref{zn}, $\intR z_n\,dx\to 0$, which contradicts $\Lambda>0$.
\smallskip

\noindent{\it Dichotomy does not occur.} Suppose that there exists 
$\Lambda_1\in (0, \Lambda)$ such that, for every $\delta>0$, 
there exist $R\ge1$, $R_n\to +\infty$ and $(y_n)_n\subset\mathbb R^N$ such that
\beq\label{dic}
\begin{split}
&\left|\int_{B_R(y_n)}z_n\,dx-\Lambda_1\right|<\delta,
\quad \left|\int_{B_{R_n}^c(y_n)}z_n\,dx-(\Lambda-\Lambda_1)\right|<\delta,\\
& \int_{D_n}z_n\,dx<\delta
\end{split}
\eeq
for all $n$ large, with
$D_n:=B_{R_n}(y_n)\setminus B_R(y_n)$ for $R_n > R$.
Let $\chi\in C^\infty_c(\mathbb R^N)$ be such that $0\le \chi\le 1$,
\[
\chi(x)=1\quad\mbox{for}\ x\in B_1,\qquad \chi(x)=0\quad\mbox{for}\ x\in B_2^c,
\]
and set $u_n^1:=\chi_n^1 u_n$ and $u_n^2:=(1-\chi_n^2)u_n$, with
\[
\chi_n^1(x):=\chi\left(\frac{x-y_n}{R}\right),\qquad
 \chi_n^2(x):=\chi\left(\frac{x-y_n}{R_n/2}\right).
\]
Then $u_n^1, u_n^2\in X_W$, 
$|\nabla\chi_n^1|_\infty\leq |\nabla\chi|_\infty$ 
and $|\nabla\chi_n^2|_\infty\leq |\nabla\chi|_\infty$, 
since $R\ge 1$ and $R_n\geq 2$ for $n$ large. Moreover, for $n$ large (so that $R_n\ge 4R$),
\[
\begin{gathered}
u_n^1=u_n,\ \ u_n^2=0\ \ \mbox{in}\ B_R(y_n);
\qquad u_n^1=0,\ \ u_n^2=u_n\ \ \mbox{in}\ B_{R_n}^c(y_n);\\
\supp(\nabla\chi_n^1)\cup\supp (\nabla\chi_n^2)\subset \overline{B_{R_n}(y_n)}\setminus B_R(y_n).
\end{gathered}
\]
In what follows, we denote by $O(\delta)$ any quantity
whose absolute value is bounded by $C\delta$, 
with $C$ independent of $n$ and $\delta$. 
Since $|u_n^i|\le|u_n|$ and 
$|\nabla u_n^i|^p\le 2^{p-1}(|\nabla u_n|^p+ |\nabla\chi|_\infty^p|u_n|^p)$, 
by \eqref{CA} and $\boldsymbol{(V_2)}$ all the integrands appearing 
in $I_{\e_n}(u_n^i)$, $\langle dI_{\e_n}(u_n^i), u_n^i\rangle$, 
$I_{\e_n}(u_n)$ and $\langle dI_{\e_n}(u_n), u_n^i\rangle$ are bounded, 
in absolute value on $D_n$, by $Cz_n$. For instance, from \eqref{dic} it follows that
\[
\begin{aligned}
\int_{D_n}A(x, u_n^1)|\nabla u_n^1|^p\, dx&\le 
C_A 2^{p-1}\int_{D_n}\left(|\nabla u_n|^p+|\nabla\chi|^p_\infty|u_n|^p\right)dx\\
&\le C\int_{D_n}z_n\, dx\le C\delta,
\end{aligned}
\]
and, by Young's inequality,
\[
\int_{D_n}A(x,u_n)|\nabla u_n|^{p-1}|u_n||\nabla\chi_n^1|\, dx
\le C\int_{D_n}\left(|\nabla u_n|^p+|u_n|^p\right)dx\le C\delta.
\]
Since the integrands coincide outside $D_n$, from \eqref{dic} we obtain
\beq\label{Juni}
I_{\e_n}(u_n^1)+I_{\e_n}(u_n^2)=I_{\e_n}(u_n)+O(\delta)= \mathfrak c+ o_n(1)+O(\delta)
\eeq
and, since $\langle dI_{\e_n}(u_n), \varphi\rangle=0$ for all $\varphi\in X_W$, 
in particular for $\varphi=u_n^i$,
\beq\label{J'uni}
\langle dI_{\e_n}(u_n^i), u_n^i\rangle=\langle dI_{\e_n}(u_n^i), u_n^i\rangle
-\langle dI_{\e_n}(u_n), u_n^i\rangle= O(\delta),\qquad i=1, 2.
\eeq
Up to a subsequence, we may assume that, for $i=1,2$, as $n\to+\infty$,
\[
\begin{aligned}
&\intR A(x, u_n^i)|\nabla u_n^i|^p\, dx\to a_i,\qquad \frac 1p\intR A_t(x, u_n^i)u_n^i|\nabla u_n^i|^p\, dx\to b_i,\\
&\intR (V+\e_nW)|u_n^i|^p\, dx\to c_i,\qquad\lambda\intR h_n|u_n^i|^r\, dx \to\eta_i,
\qquad \int_{\mathbb R^N}g|u_n^i|^q\, dx\to\gamma_i,\\
&|u_n^i|_q^p\to\zeta_i,\qquad \|u^i_n\|_V^p\to \nu_i.
\end{aligned}
\]
Then \eqref{Juni} and \eqref{J'uni} give
\beq\label{rel2}
\begin{gathered}
\frac1p(a_1+a_2)+\frac1p(c_1+c_2)-\frac1r(\eta_1+\eta_2)
-\frac1q(\gamma_1+\gamma_2)=\mathfrak c+O(\delta),\\
a_i+b_i+c_i-\eta_i-\gamma_i=O(\delta),\quad i=1,2.
\end{gathered}
\eeq
Moreover, if for some $i\in\{1,2\}$ there exist $\rho_n\to+\infty$ such that 
$u_n^i=0$ in $B_{\rho_n}$ for all $n$ large, then
\[
\intR g|u_n^i|^q\,dx\le \left(\sup_{|x|\ge\rho_n}g(x)\right)|u_n^i|_q^q,
\] 
and so, by \eqref{ginf},
\beq\label{rel1}
\gamma_i\le g_\infty\,\zeta_i^{\frac qp}.
\eeq
By $\boldsymbol{(A_3)}$ we obtain
\[
A_t(x, t)t \leq (\mu-p-\alpha_1)A(x, t),
\] 
so that $a_i+b_i\le \frac{\mu-\alpha_1}{p}a_i$; then \eqref{rel2} gives
\beq\label{rel3}
\eta_i+\gamma_i+O(\delta)=a_i+b_i+c_i\leq \frac{\mu-\alpha_1}{p}a_i+c_i.
\eeq
Hence, using \eqref{rel2}, \eqref{rel3}, $\eta_i, c_i\ge 0$, 
$\frac1p\ge\frac1{\mu-\alpha_1}\ge\frac1r$ (see \eqref{alfa12} and \eqref{uppermu}), 
we get
\beq\label{livcstar}
\begin{aligned}
\mathfrak c+O(\delta)&\ge\sum_{i=1}^2\left[\frac{\eta_i+\gamma_i-c_i}{\mu-\alpha_1}
+\frac{c_i}{p}-\frac{\eta_i}{r}-\frac{\gamma_i}{q}\right]\\
&\geq \left(\frac{1}{\mu-\alpha_1}-\frac 1 q\right)(\gamma_1+\gamma_2).
\end{aligned}
\eeq
On the other hand, by $\boldsymbol{(A_4)}$ and $\boldsymbol{(A_2)}$, 
\[
a_i+b_i\ge \frac{\alpha_2\alpha_0}{p}\lim_{n\to+\infty}\intR|\nabla u_n^i|^p\,dx,
\] 
so that, by \eqref{rel2} and \eqref{SV},
\beq\label{rel4}
\eta_i+\gamma_i+O(\delta)\ \ge\ \kappa_0\,\nu_i \ \ge\ 
\kappa_0\mathcal S_V\zeta_i,
\eeq
with $\kappa_0$ as in Section \ref{coercivo}. 
If \eqref{rel1} holds and $g_\infty>0$, \eqref{rel4} implies
\beq\label{rel5}
\eta_i+\gamma_i+O(\delta)\ \ge\ \kappa\,\gamma_i^{\frac pq},
\qquad\mbox{where}\quad \kappa:=\kappa_0\mathcal S_V g_\infty^{-\frac pq}.
\eeq
Note that, by \eqref{livcrit}, 
$\mathfrak c^*=\left(\frac{1}{\mu-\alpha_1}-\frac 1 q\right)\kappa^{\frac{q}{q-p}}$. 
Moreover, let 
\[
\omega(s):=s+ \frac{s}{\kappa_0} + \left(\frac{s}{\kappa_0\mathcal S_V}\right)^{\frac qp},\quad s\ge0,
\]
which is continuous and increasing with $\omega(0)=0$. 
If $g_\infty=0$, then \eqref{rel1}, whenever it holds, gives $\gamma_i=0$, 
and the argument below (where now $\gamma_2=0$, respectively $\gamma_1=0$, 
and \eqref{rel5} is replaced by \eqref{rel4}) 
directly leads to a contradiction, since $\omega(C\delta)\to0<\Lambda-\Lambda_1$, 
respectively $<\Lambda_1$, as $\delta\to0$. 
\smallskip

\noindent
Note that $(y_n)_n$ depends on $\delta$; we show that, 
for every $\delta>0$ small enough, 
\beq\label{cdelta}
\mathfrak c\geq \left(\frac{1}{\mu-\alpha_1}-\frac 1 q\right)s_2(\delta)-C\delta,
\eeq
where $s_2(\delta)\to \kappa^{\frac{q}{q-p}}$ as $\delta\to0$ is defined below. 
To this aim, we distinguish two cases.
\smallskip

\noindent
\emph{Case 1: $(y_n)_n$ is bounded}, say $(y_n)_n\subset B_{R_0}$ 
for some $R_0>0$. Since $u_n^2=0$ in $B_{R_n/2}(y_n)\supset B_{R_n/2-R_0}$, 
by H\"older's inequality and \eqref{K},
\[
\lambda\intR h_n|u_n^2|^r\, dx\le
\lambda |h|_{L^{\hexp}(B^c_{R_n/2-R_0})} |u_n|_{p^*}^r
\le \lambda K^r |h|_{L^{\hexp}(B^c_{R_n/2-R_0})} \to 0,
\]
because $h_n\le h\in L^{\hexp}(\RN)$ and $R_n\to+\infty$. 
Hence $\eta_2=0$; moreover, \eqref{rel1} holds for $i=2$ with $\rho_n=R_n/2-R_0$, 
so that \eqref{rel5} gives
\beq\label{beta2}
\kappa\,\gamma_2^{\frac pq}\le \gamma_2+C\delta.
\eeq
Let us show that $\gamma_2$ cannot be small. 
By \eqref{rel2} with $\eta_2=0$, $a_2+b_2\ge0$ and \eqref{rel4}, 
we have $c_2\le \gamma_2+C\delta$ and $\kappa_0\nu_2\le \gamma_2+C\delta$. 
Since $u_n^2=u_n$ in $B^c_{R_n}(y_n)$, by \eqref{dic}, \eqref{SV} and $\eta_2=0$,
\[
\Lambda-\Lambda_1-\delta\le \liminf_{n\to+\infty}\int_{B^c_{R_n}(y_n)}z_n\,dx\le 
\nu_2+c_2+\left(\frac{\nu_2}{\mathcal S_V}\right)^{\frac qp}\le \omega(\gamma_2+C\delta).
\]
Now, the function $s\mapsto \kappa s^{p/q}-s$ is positive 
on the interval $(0, \kappa^{\frac{q}{q-p}})$; thus, 
for $\delta$ small, \eqref{beta2} implies that either 
$\gamma_2\le s_1(\delta)$ or $\gamma_2\ge s_2(\delta)$, 
where $s_1(\delta)\to0$ and $s_2(\delta)\to \kappa^{\frac{q}{q-p}}$ as $\delta\to 0$. 
The first alternative is not possible for $\delta$ small, 
since $\omega(s_1(\delta)+C\delta)\to 0<\Lambda-\Lambda_1$. 
Hence $\gamma_2\ge s_2(\delta)$ and \eqref{cdelta} follows 
from \eqref{livcstar} and $\gamma_1\ge 0$.
\smallskip

\noindent
\emph{Case 2: $(y_n)_n$ is unbounded.} Up to a subsequence, 
we may assume $|y_n|\to+\infty$. Since $\supp(u_n^1)\subset B_{2R}(y_n)$, as above we have
\[
\lambda\intR h_n|u_n^1|^r\, dx\le\lambda K^r |h|_{L^{\hexp}(B_{2R}(y_n))}\to 0,
\]
hence $\eta_1=0$; moreover, \eqref{rel1} holds for $i=1$ with $\rho_n=|y_n|-2R$. 
Arguing exactly as in Case 1 with $i=1$, 
and using $\int_{B_R(y_n)}z_n\,dx\ge \Lambda_1-\delta>0$ instead of the estimate
on $B^c_{R_n}(y_n)$, we get $\gamma_1\ge s_2(\delta)$, 
and \eqref{cdelta} follows again from \eqref{livcstar}.
\smallskip

\noindent
In both cases \eqref{cdelta} holds; letting $\delta\to0$ we get 
$\mathfrak c\ge\mathfrak c^*$, which contradicts the assumption $\mathfrak c<\mathfrak c^*$. 
Therefore, dichotomy cannot occur.
\smallskip

\noindent{\it Compactness.} By the previous arguments, 
the sequence of measures $z_n\,dx$ is tight, namely 
there exists a sequence $(y_n)_n\subset\mathbb R^N$ 
such that, for every $\delta>0$, there is $R_\delta>0$ such that
\begin{equation}\label{320}
    \int_{B_{R_\delta}^c(y_n)} z_n\,dx\leq \delta\qquad\mbox{for all } n\in\N.
\end{equation}
We claim that $(y_n)_n$ is bounded. Otherwise, up to a subsequence, 
$|y_n|\to+\infty$. Then, by \eqref{320}, H\"older's inequality and \eqref{K},
\[
\lambda\intR h_n|u_n|^r\,dx\le \lambda\int_{B_{R_\delta}(y_n)}h_n|u_n|^r\,dx +\delta
\le \lambda K^r |h|_{L^{\hexp}(B_{R_\delta}(y_n))}+\delta,
\]
and, since $|h|_{L^{\hexp}(B_{R_\delta}(y_n))}\to0$, 
we get 
\[
\limsup_{n\to+\infty}\lambda\intR h_n|u_n|^r\,dx\le\delta
\quad \hbox{for every $\delta>0$,}
\]
that is,
\beq\label{stimah1}
\lim_{n\to+\infty}\intR h_n|u_n|^r\,dx=0.
\eeq
Now, up to a subsequence, we set
\begin{equation}\label{323}
\begin{aligned}
\gamma&:=\lim_{n\to+\infty}\intR g|u_n|^q\,dx\\
&=\lim_{n\rightarrow+\infty}\Big(\int_{\mathbb R^N} A(x,u_n)|\nabla u_n|^p\,dx
+\frac{1}{p}\int_{\mathbb R^N}A_t(x,u_n)u_n |\nabla u_n|^p\,dx\\
&\qquad\qquad+\int_{\mathbb R^N} (V+\e_n W)|u_n|^p\,dx\Big),
\end{aligned}
\end{equation}
where the second equality follows from \eqref{J'un} and \eqref{stimah1}.
We have $\gamma>0$: otherwise, by $\boldsymbol{(A_4)}$ and $\boldsymbol{(A_2)}$,
\[
\begin{aligned}
&\frac{\alpha_2\alpha_0}{p}\int_{\mathbb R^N} |\nabla u_n|^p\,dx+
\int_{\mathbb R^N} (V+\e_n W)|u_n|^p\,dx\\
&\qquad\le\frac{1}{p} \int_{\mathbb R^N} (pA(x,u_n)+
A_t(x,u_n)u_n)|\nabla u_n|^p\,dx+\int_{\mathbb R^N} (V+\e_nW)|u_n|^p\,dx\to 0,
\end{aligned}
\]
so that $\intR z_n\,dx\to 0$ by \eqref{ce1} and \eqref{stimah1}, which contradicts $\Lambda>0$.
On the other hand, up to a subsequence, let $\displaystyle \zeta:=\lim_{n\to+\infty}|u_n|_q^p$; 
by \eqref{320},
\[
\intR g|u_n|^q\,dx\le \left(\sup_{|x|\ge |y_n|-R_\delta}g(x)\right)|u_n|_q^q+|g|_\infty\,\delta,
\]
hence, by \eqref{ginf}, $\gamma\le g_\infty\zeta^{\frac qp}+|g|_\infty\delta$ 
for every $\delta>0$, i.e., $\gamma\le g_\infty\zeta^{\frac qp}$. 
In particular, if $g_\infty=0$ we have $\gamma=0$, a contradiction. 
If $g_\infty>0$, reasoning as in the proof of \eqref{rel4}--\eqref{rel5} (now without error terms), 
we get $\gamma\ge\kappa_0\mathcal S_V\zeta\ge\kappa\gamma^{\frac pq}$, hence
\[
\gamma\geq \kappa^{\frac{q}{q-p}}=
\left(\kappa_0\,\mathcal S_V g_\infty^{-\frac p q}\right)^{\frac{q}{q-p}}.
\]
Then, reasoning as in the proof of \eqref{livcstar} with \eqref{Jun}, 
\eqref{323} and \eqref{stimah1}, we obtain
\[
\mathfrak c=\lim_{n\rightarrow+\infty}I_{\e_n}(u_n)\geq \left(\frac{1}{\mu-\alpha_1}
-\frac 1 q\right) \gamma \geq \mathfrak c^*,
\]
which contradicts $\mathfrak c<\mathfrak c^*$. Hence, $(y_n)_n$ is 
bounded, say $|y_n|\leq R_0$ for all $n$, and \eqref{320} implies
\beq\label{tight}
\int_{B^c_{R_0+R_\delta}}z_n\,dx\le \delta\qquad\mbox{for all } n\in\N.
\eeq
\smallskip

\noindent{\bf Step 5:} {\it $u_n\to u_0$ in $W^{1,p}(\RN)$.}

\noindent Let $v_n:=u_n-u_0$. By Steps 2 and 3, 
$|v_n|_\infty\le C$; by \eqref{ae}, $v_n\to0$ a.e.; 
by Rellich's Theorem, $v_n\to 0$ in $L^p_{\rm loc}(\RN)$. 
Let $\xi:=\frac{C_A^2}{4p^2\alpha_0^2}$, with $C_A$ as in \eqref{CA}, and, as in \cite{BMP}, consider 
$\Psi(s):=s\, e^{\xi s^2}$. Then $\Psi'(s)=(1+2\xi s^2)e^{\xi s^2}\ge 1$ and
\beq\label{Psi}
\alpha_0\Psi'(s)-\frac{C_A}{p}|\Psi(s)|\ge e^{\xi s^2}
\left(\alpha_0+2\alpha_0\xi s^2-\frac{C_A}{p}|s|\right)\geq \frac{\alpha_0}{2}\qquad\mbox{for all } s\in\R,
\eeq
because the discriminant of 
$2\alpha_0\xi s^2-\frac{C_A}{p} s+\frac{\alpha_0}{2}$ is $\frac{C_A^2}{p^2}-4\alpha_0^2\xi=0$.\\
Fix $R>0$ and $\chi\in C^\infty_c(\RN)$ with $0\le\chi\le1$, 
$\chi=1$ in $B_R$ and $\supp\chi\subset B_{2R}$. 
The function $\chi\Psi(v_n)$ belongs to $X_W$ (it is bounded, 
belongs to $W^{1,p}(\RN)$ and has compact support), 
so we can take it as a test function in \eqref{a}:
\beq\label{testpsi}
\begin{aligned}
0\ =\ &\intR A(x,u_n)|\nabla u_n|^{p-2}\nabla u_n\cdot\nabla v_n\,\Psi'(v_n)\chi\,dx\\
&+\intR A(x,u_n)|\nabla u_n|^{p-2}\nabla u_n\cdot\nabla \chi\,\Psi(v_n)\,dx\\
&+\frac1p\intR A_t(x,u_n)|\nabla u_n|^{p}\chi\Psi(v_n)\,dx\\
&+\intR\left[(V+\e_nW)|u_n|^{p-2}u_n-
\lambda h_n|u_n|^{r-2}u_n-g|u_n|^{q-2}u_n\right]\chi\Psi(v_n)\,dx.
\end{aligned}
\eeq
Since $|\Psi(v_n)|\le C$ and $\Psi(v_n)\to0$ a.e., 
by the Dominated Convergence Theorem (recall that $V$, $W$ are bounded 
on $B_{2R}$, $0\le h_n\le h$ with $h\in L^1(B_{2R})$ and $|u_n|_\infty\le C$) 
the last integral in \eqref{testpsi} tends to $0$.\\ 
Moreover, by \eqref{CA} and H\"older's inequality, we have that
\[
\left|\intR A(x,u_n)|\nabla u_n|^{p-2}\nabla u_n\cdot\nabla \chi\,\Psi(v_n)\,dx\right|\
\le\ C |\nabla u_n|_p^{p-1}|\Psi(v_n)|_{L^p(B_{2R})}\ \to\ 0.
\]
Let $E_n:=\left(|\nabla u_n|^{p-2}\nabla u_n-
|\nabla u_0|^{p-2}\nabla u_0\right)\cdot\nabla v_n\ge0$. 
We write
\[
\begin{aligned}
|\nabla u_n|^{p-2}\nabla u_n\cdot\nabla v_n&=E_n+|\nabla u_0|^{p-2}\nabla u_0\cdot\nabla v_n,\\
|\nabla u_n|^{p}&=E_n+|\nabla u_0|^{p-2}\nabla u_0\cdot\nabla v_n
+|\nabla u_n|^{p-2}\nabla u_n\cdot\nabla u_0.
\end{aligned}
\]
By \eqref{CA} and the Dominated Convergence Theorem, we obtain
\[
\begin{split}
&A(x,u_n)\Psi'(v_n)\chi|\nabla u_0|^{p-2}\nabla u_0\to A(x,u_0)\chi|\nabla u_0|^{p-2}\nabla u_0,
\quad \hbox{strongly in $L^{p'}(\RN)$,}\\
&\chi|\Psi(v_n)||\nabla u_0|^{p-1}\to 0\quad \hbox{strongly in $L^{p'}(\RN)$,}
\end{split}
\]
while $\nabla v_n\rightharpoonup 0$ weakly in $L^p(\RN)$; 
similarly, $\chi|\Psi(v_n)||\nabla u_0|\to 0$ strongly in $L^p(\RN)$, 
while $(|\nabla u_n|^{p-1})_n$ is bounded in $L^{p'}(\RN)$. 
Hence, from \eqref{testpsi} and \eqref{CA} we obtain
\[
\intR\left(A(x,u_n)\Psi'(v_n)-\frac{C_A}{p}|\Psi(v_n)|\right)E_n\chi\,dx\le o_n(1),
\]
and so, by $\boldsymbol{(A_2)}$ and \eqref{Psi}, $\frac{\alpha_0}{2}\int_{B_R}E_n\,dx\to 0$. 
By well-known inequalities for the $p$-Laplacian (namely, $E_n\ge c_p|\nabla v_n|^p$ 
if $p\ge2$, while, if $1<p<2$, $|\nabla v_n|^p\le c_p E_n^{p/2}(|\nabla u_n|+|\nabla u_0|)^{(2-p)p/2}$ 
together with H\"older's inequality), we infer that $\nabla u_n\to\nabla u_0$ in $L^p(B_R)$. 
Since $V$ is bounded and $v_n\to0$ in $L^p(B_R)$, we conclude that $u_n\to u_0$ 
in $W^{1,p}(B_R)$ for every $R>0$.\\
Now, let $\delta>0$ and $R:=R_0+R_\delta$. 
By \eqref{tight} and the weak lower semicontinuity of the norm in $W^{1,p}(B^c_R)$,
\[
\int_{B^c_R}\left(|\nabla u_0|^p+V|u_0|^p\right)dx
\le\liminf_{n\to+\infty}\int_{B^c_R}\left(|\nabla u_n|^p+V|u_n|^p\right)dx\le\delta,
\]
therefore
\[
\limsup_{n\to+\infty}\|u_n-u_0\|_V^p\le 
\lim_{n\to+\infty}\int_{B_R}\left(|\nabla v_n|^p+V|v_n|^p\right)dx+2^{p-1}\cdot 2\delta= 2^p\delta.
\]
Since $\delta>0$ is arbitrary, $u_n\to u_0$ in $W^{1,p}(\RN)$.
\smallskip

\noindent{\bf Step 6:} {\it $I_{\e_n}(u_n)\to I_V(u_0)$ and $u_0\ne0$.}

\noindent First, $\e_n\intR W|u_n|^p\,dx\to 0$: indeed, 
with $R=R_0+R_\delta$ as above, by \eqref{tight},
\[
\e_n\intR W|u_n|^p\,dx\le \e_n\max_{\overline{B_R}}W\, |u_n|_p^p+\delta\le C\e_n+\delta.
\]
Next, since $\nabla u_n\to\nabla u_0$ in $L^p(\RN)$, 
$|\nabla u_n|^p\to|\nabla u_0|^p$ in $L^1(\RN)$; 
together with \eqref{ae}, \eqref{CA} and the continuity of $A(x,\cdot)$, this gives
\[
\intR A(x,u_n)|\nabla u_n|^p\,dx\to\intR A(x,u_0)|\nabla u_0|^p\,dx.
\]
Finally, $u_n\to u_0$ in $L^\ell(\RN)$ for all $\ell\in[p,p^*]$; hence, also by H\"older's inequality,
\[
\begin{gathered}
\intR V|u_n|^p\,dx\to\intR V|u_0|^p\,dx,\qquad \intR g|u_n|^q\,dx\to\intR g|u_0|^q\,dx,\\
\intR h|u_n|^r\,dx\to\intR h|u_0|^r\,dx.
\end{gathered}
\]
Moreover, by H\"older's inequality, \eqref{K} and \eqref{hepsprop},
\[
\left|\intR h_n|u_n|^r\,dx-\intR h|u_n|^r\,dx\right|\le |h-h_n|_{\hexp}K^r\to0,
\]
so that also $\intR h_n|u_n|^r\,dx\to\intR h|u_0|^r\,dx$. 
Thus 
\[
I_V(u_0)=\lim_{n\to+\infty} I_{\e_n}(u_n)=\mathfrak c>0,
\]
and in particular $u_0\ne 0$.
\smallskip

\noindent{\bf Step 7:} {\it $u_0$ is a critical point of $I_V$.}

\noindent Let $\varphi\in C^\infty_c(\RN)$. Then $\varphi\in X_W$ and
\beq\label{stimader}\begin{aligned}
\left|\langle d I_V(u_0), \varphi\rangle\right|&=\left|\langle d I_V(u_0), \varphi\rangle-\langle d I_{\e_n}(u_n), \varphi\rangle\right|\\
&\leq \intR |A(x, u_0)|\left||\nabla u_0|^{p-2}\nabla u_0-|\nabla u_n|^{p-2}\nabla u_n\right||\nabla\varphi|\, dx\\
&\quad +\intR |A(x, u_n)-A(x, u_0)||\nabla u_n|^{p-1}|\nabla\varphi|\, dx\\
&\quad+\frac 1 p \intR |A_t(x, u_0)|\left||\nabla u_0|^p-|\nabla u_n|^p\right||\varphi|\, dx\\
&\quad+\frac 1 p\intR |A_t(x, u_n)-A_t(x, u_0)||\nabla u_n|^p|\varphi|\, dx\\
&\quad+\intR V(x)\left||u_0|^{p-2}u_0-|u_n|^{p-2}u_n\right||\varphi|\, dx\\
&\quad+\e_n\intR W(x)|u_n|^{p-1}|\varphi|\, dx\\
&\quad+\lambda\intR h(x)\left||u_0|^{r-2}u_0-|u_n|^{r-2}u_n\right||\varphi|\, dx\\
&\quad+\lambda\intR (h-h_n)|u_n|^{r-1}|\varphi|\, dx\\
&\quad+\intR g(x)\left||u_0|^{q-2}u_0-|u_n|^{q-2}u_n\right||\varphi|\, dx.
\end{aligned}\eeq
By Steps 5 and 6, \eqref{ae}, \eqref{CA} and the Dominated Convergence Theorem 
(reasoning as in \cite[Proposition 6.8]{CandelaSalvatoreSportelli2022}), 
every term on the right-hand side of \eqref{stimader} tends to zero as $n\to+\infty$. 
As for the term involving the coercive potential $W$, by H\"older's inequality and Step 1,
\[
\begin{aligned}
\e_n \intR W(x)|u_n|^{p-1}|\varphi|\, dx&\leq 
\e_n^{\frac1p}\left(\e_n\intR W(x)|u_n|^p\, dx\right)^{\frac{p-1}{p}}
\left(\intR W(x)|\varphi|^p\, dx\right)^{\frac 1 p}\\
&\leq C\e_n^{\frac 1 p}\to 0,
\end{aligned}
\]
while, as for the term due to the truncation of $h$, 
by H\"older's inequality, \eqref{K} and \eqref{hepsprop},
\[
\lambda\intR (h-h_n)|u_n|^{r-1}|\varphi|\, dx\le\lambda |h-h_n|_{\hexp}K^{r-1} |\varphi|_{p^*}\to0.
\]
Hence $\langle dI_V(u_0),\varphi\rangle=0$ for all $\varphi\in C^\infty_c(\RN)$. 
Finally, if $\varphi\in X$, there exist $\varphi_k\in C^\infty_c(\RN)$ such 
that $\varphi_k\to\varphi$ in $W^{1,p}(\RN)$ and a.e. in $\RN$, 
with $|\varphi_k|_\infty\le |\varphi|_\infty$ 
(take mollifications of cut-offs of $\varphi$ and pass to a subsequence). 
Since $u_0\in L^\infty(\RN)$, by \eqref{CA}, H\"older's inequality and the 
Dominated Convergence Theorem $\langle dI_V(u_0),\varphi_k\rangle\to\langle dI_V(u_0),\varphi\rangle$, 
so that $\langle dI_V(u_0),\varphi\rangle=0$ for all $\varphi\in X$.
\end{proof}

\begin{proof}[Proof of Theorem \ref{main}]
Let $\lambda>\lambda^*$, with $\lambda^*$ given by Lemma \ref{lemmalivelli}, 
take $\e_n\to0^+$, $\e_n\le 1$, and let $u_n:=u_{\e_n}\in X_W$ be the 
critical points of $I_{\e_n}$ found above. By \eqref{stimaimportantefunzionale}, 
up to a subsequence, $I_{\e_n}(u_n)\to\mathfrak c\in[\alpha^*,\alpha^{**}]\subset(0,\mathfrak c^*)$. 
Then Proposition \ref{importante} provides a nontrivial critical point $u_0\in X$ of $I_V$, 
i.e., a nontrivial weak bounded solution of \eqref{pb0bis}. The fact that $u_0$ 
can be chosen positive is proved in Section \ref{secpos}.
\end{proof}

\begin{proof}[Proof of Corollary \ref{corg0}]
If $g(x)\to0$ as $|x|\to+\infty$, then $g_\infty=0$ in \eqref{ginf}; 
hence $\mathfrak c^*=+\infty$ and $\lambda^*=0$ in \eqref{lambdastar}, 
so that Lemma \ref{lemmalivelli} gives $0<\alpha^*\le I_{\e}(u_\e)\le\alpha^{**}<+\infty$ 
for every $\lambda>0$. Proposition \ref{importante} holds with $\mathfrak c^*=+\infty$: 
indeed, in its proof the condition $\mathfrak c<\mathfrak c^*$ is used only to rule out 
dichotomy and to prove that $(y_n)_n$ is bounded in the compactness case, 
and if $g_\infty=0$ both facts follow without any restriction on $\mathfrak c$. 
Namely, dichotomy is excluded by the remark after \eqref{rel5}, 
while in the compactness case, if $(y_n)_n$ were unbounded, 
we would get $\gamma=0$, which has been shown to contradict $\Lambda>0$. 
If $g\equiv0$, the exponent $q\in(r,p^*)$ is fixed arbitrarily: it only 
enters the proof through the auxiliary estimates of Step 2 of 
Proposition \ref{importante} (e.g., the definition of $\alpha^\sharp$), 
the definition of $z_n$ in \eqref{zn} and the function $\omega$ in Step 4. 
Hence the proof of Theorem \ref{main} applies for every $\lambda>0$, 
and the solution can be chosen positive by Section \ref{secpos}.
\end{proof}


\section{Positive solutions}\label{secpos}

In this section we show that the solution found in Theorem \ref{main} 
can be chosen positive. To this aim, we replace the nonlinearity \eqref{gxt} by its truncation
\[\begin{aligned}
&f^+(x,t):=\lambda h(x)(t^+)^{r-1}+g(x)(t^+)^{q-1},\\ 
&F^+(x,t):=\int_0^tf^+(x,s)\,ds=\frac\lambda r h(x)(t^+)^r+\frac1q g(x)(t^+)^q,
\end{aligned}
\]
and we denote by $I_V^+$, $I_W^+$, $I_\e^+$ 
the functionals obtained from $I_V$, $I_W$, $I_\e$ by replacing $|u|^r$ 
and $|u|^q$ with $(u^+)^r$ and $(u^+)^q$.

\begin{lemma}\label{lemmapos}
The whole argument of Sections \ref{coercivo} and \ref{approximation} 
applies to $I_W^+$, $I_\e^+$ and $I_V^+$, and provides, 
for every $\lambda>\lambda^*$, a nontrivial critical point 
$u_0\in X$ of $I_V^+$ with $\alpha^*\le I_V^+(u_0)\le\alpha^{**}$, 
with $\alpha^*$, $\alpha^{**}$, $\lambda^*$ as in Lemma \ref{lemmalivelli}.
\end{lemma}

\begin{proof}
We only point out the properties of the nonlinearity which are used 
in Sections \ref{coercivo} and \ref{approximation}, and we check that they still hold for $f^+$.\\
(a) {\it Growth and behaviour at the origin.} We have 
$0\le (t^+)^{s}\le|t|^s$ and $|f^+(x,t)|\le\lambda h(x)|t|^{r-1}+g(x)|t|^{q-1}$ 
for all $t\in\R$ and $s>0$; hence all the upper bounds involving $f$ and $F$ 
(in particular the lower bound for $I_\e$ in Lemma \ref{lemmalivelli}, 
the estimates of the terms (III) and (IV) in Step 2, the bounds by $z_n$ 
in Step 4, \eqref{rel1}, and all the dominated convergence arguments) 
hold with $f^+$, $F^+$ in place of $f$, $F$. Moreover, 
the maps $t\mapsto (t^+)^{r-1}$, $t\mapsto(t^+)^{q-1}$ 
are continuous, so the continuity arguments in Steps 5--7 
and in the proof of (iv) in Section \ref{coercivo} are unchanged.\\
(b) {\it Homogeneity.} Since $(t^+)^{s-1}t=(t^+)^s$, we have
\[
f^+(x,t)t=\lambda h(x)(t^+)^r+g(x)(t^+)^q,
\quad \mu F^+(x,t)\le f^+(x,t)t,\quad F^+(x,t)\ge0,
\]
for a.e. $x\in\RN$ and all $t\in\R$. These are exactly 
the relations used in Step 1, in \eqref{J'un}, \eqref{rel2}--\eqref{livcstar} 
and \eqref{323}, and in the verification of the assumptions 
of \cite{CandelaSalvatoreSportelli2022} in Remark \ref{rem-CSS}. 
As for the $L^\infty$ estimate of \cite[Proposition 6.3]{CandelaSalvatoreSportelli2022}, 
there only the sign condition $f(x,t)t\ge0$ is used (in \cite{CandelaSalvatoreSportelli2022} 
it is deduced from $(g_3)$, but strict positivity is not needed)
to estimate the right-hand side of \cite[(6.6)]{CandelaSalvatoreSportelli2022} from above, which still holds; 
for $t<0$ we even have $f^+(x,t)=0$.\\
(c) {\it Mountain pass geometry.} Since $\bar u\ge0$, we have 
$I_W^+(s\bar u)=I_W(s\bar u)$ and $I^+_\e(s\bar u)=I_\e(s\bar u)$ for 
all $s\ge0$, so that $\alpha^{**}$ and $\lambda^*$ are the same as before.\\
Therefore the proofs of Theorem \ref{pbcoercivo}, Lemma \ref{lemmalivelli} 
and Proposition \ref{importante} apply verbatim.
\end{proof}

\begin{proposition}\label{proppos}
Let $u_0\in X$ be a critical point of $I_V^+$. 
Then $u_0\ge0$ a.e. in $\RN$, and $u_0$ is a weak solution of \eqref{pb0bis}. 
Moreover, if $u_0\not\equiv0$, then 
\[
\essinf_{B_R}u_0>0 \quad \hbox{for every $R>0$.}
\]
\end{proposition}

\begin{proof}
Let $u_0^-:=\min\{u_0,0\}$. Since $u_0\in X$, also $u_0^-\in X$, 
with $\nabla u_0^-=\nabla u_0$ a.e. in $\{u_0<0\}$ and $\nabla u_0^-=0$ a.e. in $\{u_0\ge0\}$. 
Moreover, $|u_0|^{p-2}u_0u_0^-=|u_0^-|^p$ and $f^+(x,u_0)u_0^-=0$ a.e. in $\RN$. 
Hence, taking $\varphi=u_0^-$ in $\langle dI_V^+(u_0),\varphi\rangle=0$, 
by $\boldsymbol{(A_4)}$, $\boldsymbol{(A_2)}$ and $\boldsymbol{(V_2)}$ we obtain
\[
\begin{aligned}
0&=\int_{\{u_0<0\}}A(x,u_0)|\nabla u_0|^p\,dx+
\frac1p\int_{\{u_0<0\}}A_t(x,u_0)u_0|\nabla u_0|^p\,dx\\
&\quad+\intR V(x)|u_0^-|^p\,dx\\
&=\frac1p\int_{\{u_0<0\}}\left(pA(x,u_0)+A_t(x,u_0)u_0\right)|\nabla u_0|^p\,dx+
\intR V(x)|u_0^-|^p\,dx\\
&\ge\frac{\alpha_2\alpha_0}{p}\intR|\nabla u_0^-|^p\,dx+m\intR|u_0^-|^p\,dx.
\end{aligned}
\]
Thus $u_0^-=0$, i.e., $u_0\ge0$ a.e. in $\RN$. 
Then $f^+(x,u_0)=f(x,u_0)$ a.e. in $\RN$, so that 
$\langle dI_V(u_0),\varphi\rangle=\langle dI_V^+(u_0),\varphi\rangle=0$ for all $\varphi\in X$.\\
Now, assume $u_0\not\equiv0$. By $\boldsymbol{(A_1)}$ there exists $C>0$ such that 
$|A(x,u_0)|+|A_t(x,u_0)|\le C$ a.e. in $\RN$; set $c:=\frac{C}{p\alpha_0}$. 
Let $\psi\in X$ have compact support and satisfy $\psi\ge0$ a.e. in $\RN$. 
Then $\varphi:=e^{-cu_0}\psi\in X$ and $\nabla\varphi=e^{-cu_0}(\nabla\psi-c\,\psi\nabla u_0)$, 
so that $\langle dI_V(u_0),\varphi\rangle=0$ becomes
\[
\begin{aligned}
&\intR e^{-cu_0}A(x,u_0)|\nabla u_0|^{p-2}\nabla u_0\cdot\nabla\psi\,dx
+\intR V(x)e^{-cu_0}u_0^{p-1}\psi\,dx\\
&\quad=\intR\left(c\,A(x,u_0)-\frac1pA_t(x,u_0)\right)e^{-cu_0}|\nabla u_0|^p\psi\,dx\\
&\qquad+\intR f(x,u_0)e^{-cu_0}\psi\,dx\ \ge\ 0,
\end{aligned}
\]
since $c\,A(x,u_0)\ge c\,\alpha_0=\frac Cp\ge\frac1pA_t(x,u_0)$ by $\boldsymbol{(A_2)}$, 
and $f(x,u_0)\ge0$ by $\boldsymbol{(f_0)}$--$\boldsymbol{(f_1)}$. 
By density, the left-hand side is nonnegative also for every nonnegative 
$\psi\in W^{1,p}(\RN)$ with compact support. Therefore, $u_0$ is a nonnegative weak supersolution of
\[
-{\rm div}\left(e^{-cu_0}A(x,u_0)|\nabla u|^{p-2}\nabla u\right)+V(x)e^{-cu_0}|u|^{p-2}u=0
\quad\mbox{in }\RN,
\]
where, as $u_0$ is bounded, the coefficient $e^{-cu_0}A(x,u_0)$ is measurable and bounded 
between two positive constants, and $Ve^{-cu_0}\in L^\infty(\RN)$. 
Hence, by the weak Harnack inequality (see \cite[Theorem 1.2]{Trudinger1967}), 
for every $R>0$ there exist $s>0$ and $C_R>0$ such that
\[
|u_0|_{L^s(B_{2R})}\le C_R\,\essinf_{B_R}u_0.
\]
If $R$ is so large that $u_0\not\equiv0$ in $B_{2R}$, this gives $\essinf_{B_R}u_0>0$, 
and the claim follows for every $R>0$, since $R\mapsto\essinf_{B_R}u_0$ is nonincreasing.
\end{proof}

By Lemma \ref{lemmapos} and Proposition \ref{proppos}, 
for every $\lambda>\lambda^*$ (for every $\lambda>0$ if $g_\infty=0$) 
problem \eqref{pb0bis} has a weak bounded solution $u_0$ with $\essinf_{B_R}u_0>0$ for every $R>0$, 
which completes the proofs of Theorem \ref{main} and Corollary \ref{corg0}.

\begin{remark}
In the proof of Proposition \ref{proppos} neither the boundedness of $h$ 
nor any regularity of $A(\cdot,t)$ is needed: the term containing $h$ is nonnegative and can be dropped, 
while the weak Harnack inequality only requires measurable coefficients.
\end{remark}



\begin{thebibliography}{99}

\bibitem{Antman2005}
S.~S.~Antman,
\textit{Nonlinear Problems of Elasticity}, 2nd ed., Springer, New York, 2005.

\bibitem{ArcoyaBoccardo1996}
D.~Arcoya, L.~Boccardo,
Critical points for multiple integrals of the calculus of variations,
\textit{Arch. Ration. Mech. Anal.} \textbf{134} (1996), 249--274.

\bibitem{ArioliGazzola1998}
G.~Arioli, F.~Gazzola,
On a quasilinear elliptic differential equation in unbounded domains,
\textit{Rend. Istit. Mat. Univ. Trieste} \textbf{30} (1998), 113--128.

\bibitem{BartschWang1995}
T.~Bartsch, Z.-Q.~Wang,
Existence and multiplicity results for some superlinear elliptic problems on $\RN$,
\textit{Comm. Partial Differential Equations} \textbf{20} (1995), 1725--1741.

\bibitem{BenciFortunato}
V.~Benci, D.~Fortunato, 
Discreteness conditions of the spectrum of Schr\"odinger operators, 
\textit{J. Math. Anal. Appl.} \textbf{64} (1978), 695--700.

\bibitem{BMP}
L.~Boccardo, F.~Murat, J.~P.~Puel, 
Existence of bounded solutions for nonlinear elliptic unilateral problems, 
\textit{Ann. Mat. Pura Appl. IV Ser.} \textbf{152} (1988), 183--196.

\bibitem{CandelaPalmieri2006}
A.~M.~Candela, G.~Palmieri, 
Multiple solutions of some nonlinear variational problems,
\textit{Adv. Nonlinear Stud.} \textbf{6} (2006), 269--286.

\bibitem{CandelaPalmieri2009}
A.~M.~Candela, G.~Palmieri, 
Infinitely many solutions of some nonlinear variational equations,
\textit{Calc. Var. Partial Differential Equations} \textbf{34} (2009), 495--530.

\bibitem{CandelaPalmieri2009I}
A.~M.~Candela, G.~Palmieri, 
Some abstract critical point theorems and applications, 
in: X.~Hou, X.~Lu, A.~Miranville, J.~Su, J.~Zhu (eds.), 
\textit{Dynamical Systems, Differential Equations and Applications},
\textit{Discrete Contin. Dyn. Syst. Suppl.} \textbf{2009}, 133--142.

\bibitem{CandelaPalmieriSalvatore2025}
A.~M.~Candela, G.~Palmieri, A.~Salvatore, 
A dichotomy result for a modified Schr\"odinger equation on unbounded domains, 
\textit{NoDEA Nonlinear Differential Equations Appl.} \textbf{33} (2026), Paper No.~18, 37 pp.

\bibitem{CandelaSalvatore2020}
A.~M.~Candela, A.~Salvatore, Existence of radial bounded solutions 
for some quasilinear elliptic equations in $\RN$, 
\textit{Nonlinear Anal.} \textbf{191} (2020), Paper No.~111625, 26 pp.

\bibitem{CandelaSalvatoreSportelli2022}
A.~M.~Candela, A.~Salvatore, C.~Sportelli, 
Bounded solutions for quasilinear modified Schr\"odinger equations,
\textit{Calc. Var. Partial Differential Equations} \textbf{61} (2022), no.~6, Paper No.~220, 28 pp.

\bibitem{CaninoDegiovanni1995}
A.~Canino, M.~Degiovanni,
Nonsmooth critical point theory and quasilinear elliptic equations, 
in: A.~Granas, M.~Frigon, G.~Sabidussi (eds.),
\textit{Topological Methods in Differential Equations and Inclusions}, 
NATO Adv. Sci. Inst. Ser. C Math. Phys. Sci. \textbf{472}, Kluwer Acad. Publ., Dordrecht, 1995, 1--50.

\bibitem{Cazenave2003}
T.~Cazenave,
\textit{Semilinear Schr\"odinger Equations}, Courant Lect. Notes Math. \textbf{10},
Amer. Math. Soc., Providence, RI, 2003.

\bibitem{Ciarlet1988}
P.~G.~Ciarlet,
\textit{Mathematical Elasticity}, Vol.~I, North-Holland, Amsterdam, 1988.

\bibitem{CorvellecDegiovanniMarzocchi1993}
J.-N.~Corvellec, M.~Degiovanni, M.~Marzocchi,
Deformation properties for continuous functionals and critical point theory,
\textit{Topol. Methods Nonlinear Anal.} \textbf{1} (1993), 151--171.

\bibitem{JAMB}
J.~M.~B.~do~\'O, 
Solutions to perturbed eigenvalue problems of the $p$-Laplacian in $\RN$, 
\textit{Electron. J. Differential Equations} \textbf{1997}, No.~11, 15 pp.

\bibitem{Lions1969}
J.-L.~Lions,
\textit{Quelques m\'ethodes de r\'esolution des probl\`emes aux limites non lin\'eaires},
Dunod, Paris, 1969.

\bibitem{Lions1984I}
P.-L.~Lions, 
The concentration-compactness principle in the calculus of variations. 
The locally compact case. Part I, 
\textit{Ann. Inst. H. Poincar\'e Anal. Non Lin\'eaire} \textbf{1} (1984), 109--145.

\bibitem{Lions1984II}
P.-L.~Lions, 
The concentration-compactness principle in the calculus of variations. 
The locally compact case. Part II, 
\textit{Ann. Inst. H. Poincar\'e Anal. Non Lin\'eaire} \textbf{1} (1984), 223--283.

\bibitem{LiuWang2003}
J.-Q.~Liu, Z.-Q.~Wang,
Soliton solutions for quasilinear Schr\"odinger equations. I,
\textit{Proc. Amer. Math. Soc.} \textbf{131} (2003), 441--448.

\bibitem{LiuWang2014}
J.-Q.~Liu, Z.-Q.~Wang, 
Multiple solutions for quasilinear elliptic equations
with a finite potential well, 
\textit{J. Differential Equations} \textbf{257} (2014), 2874--2899.

\bibitem{LiuLiuWang2013}
X.-Q.~Liu, J.-Q.~Liu, Z.-Q.~Wang, 
Quasilinear elliptic equations via perturbation method, 
\textit{Proc. Amer. Math. Soc.} \textbf{141} (2013), 253--263.

\bibitem{LiuWangWang2004}
J.-Q.~Liu, Y.-Q.~Wang, Z.-Q.~Wang,
Solutions for quasilinear Schr\"odinger equations via the Nehari method,
\textit{Comm. Partial Differential Equations} \textbf{29} (2004), 879--901.

\bibitem{LiuZheng2011}
C.~Liu, Y.~Zheng,
Existence of nontrivial solutions for $p$-Laplacian equations in $\RN$, 
\textit{J. Math. Anal. Appl.} \textbf{380} (2011), 669--679.

\bibitem{PoppenbergSchmittWang2002}
M.~Poppenberg, K.~Schmitt, Z.-Q.~Wang,
On the existence of soliton solutions to quasilinear Schr\"odinger equations,
\textit{Calc. Var. Partial Differential Equations} \textbf{14} (2002), 329--344.

\bibitem{Rabinowitz1992}
P.~H.~Rabinowitz, 
On a class of nonlinear Schr\"odinger equations, 
\textit{Z. Angew. Math. Phys.} \textbf{43} (1992), 270--291.

\bibitem{Ruzicka2000}
M.~R\r{u}\v{z}i\v{c}ka,
\textit{Electrorheological Fluids: Modeling and Mathematical Theory}, Lecture Notes in Math. \textbf{1748},
Springer, Berlin, 2000.

\bibitem{Sch} H.~Scheff\'e, 
A useful convergence theorem for probability distributions, \textit{Ann. Math. Statist.} \textbf{18} (1947), 434--438.

\bibitem{Trudinger1967}
N.~S.~Trudinger,
On Harnack type inequalities and their application to quasilinear elliptic equations,
\textit{Comm. Pure Appl. Math.} \textbf{20} (1967), 721--747.

\bibitem{Vazquez2007}
J.~L.~V\'azquez,
\textit{The Porous Medium Equation. Mathematical Theory},
Oxford University Press, Oxford, 2007.

\end{thebibliography}
\end{document}